\documentclass[12pt,a4paper,twoside]{article}
\usepackage[a4paper,left=26mm,right=26mm,top=28mm,bottom=28mm]{geometry}
\usepackage{amsmath,amsfonts,amssymb,amsthm}
\usepackage{tikz} \usetikzlibrary{positioning,arrows}

\usepackage{marginnote}

\usepackage[hidelinks]{hyperref}

\usepackage{lmodern}
\usepackage{microtype}

\usepackage[
  backend=biber,
  style=numeric,        
  sorting=nyt,
  maxbibnames=5,        
  minbibnames=1,
  giveninits=true,      
  doi=true,
  url=true,
  isbn=false,
  eprint=false
]{biblatex}

\DeclareFieldFormat{doi}{%
  \mkbibacro{DOI}\addcolon\space
  \href{https://doi.org/#1}{\nolinkurl{#1}}}
\AtEveryBibitem{%
  \iffieldundef{doi}{}{\clearfield{url}}%
}
\renewbibmacro{in:}{}

\def\zvec#1#2{\left(\begin{matrix}#1\cr #2\end{matrix}\right)}

\newcommand{\del}{\partial}

\newcommand{\id}{\mathrm{id}}

\newcommand{\sgn}{\mathrm{sign}}

\def\R{\mathbb{R}}

\def\N{\mathbb{N}}
\def\Z{\mathbb{Z}}
\def\C{\mathbb{C}}
\def\mP{\mathbb{P}}

\def\mV{\mathbb{V}}
\def\mW{\mathbb{W}}
\def\mA{\mathbb{A}}
\def\vth{\vartheta}
\def\fhi{\varphi}
\def\eps{\varepsilon}

\newcommand\cA{\mathcal{A}}

\newcommand\cD{\mathcal{D}}

\newcommand\cJ{\mathcal{J}}

\newcommand\cP{\mathcal{P}}

\newcommand\cW{\mathcal{W}}

\newcommand\DD{D}

\renewcommand{\Re}{\operatorname{Re}}
\renewcommand{\Im}{\operatorname{Im}}
\newcommand{\ra}{\rangle}
\newcommand{\la}{\langle}

\def\twoscaleto{\stackrel{2}{\rightharpoonup}}

\newtheorem{theorem}{Theorem}[section]
\newtheorem{definition}[theorem]{Definition} 
\newtheorem{lemma}[theorem]{Lemma}
\newtheorem{corollary}[theorem]{Corollary}
\newtheorem{proposition}[theorem]{Proposition}
\newtheorem{remark}[theorem]{Remark}

\numberwithin{equation}{section}

\begin{document}

\thispagestyle{empty}
\begin{center}
  ~\vskip1mm

  {\Large\bf Local spectral flow indices for honeycomb\\[2mm]
    media and other perturbed periodic media\\[3.5mm] with edges or
    interfaces}

  \vskip7mm
  {\large Ben Schweizer\footnotemark[1]}
  
  \vskip3mm 
  18. December 2026
  
  \footnotetext[1]{Technische Universität Dortmund, Fakult\"at f\"ur
    Mathematik, Vogelpothsweg 87, D-44227 Dortmund,
    ben.schweizer$@$tu-dortmund.de }

\end{center}

\vskip2mm
\begin{center}
  \begin{minipage}[c]{0.9\textwidth} {\bf Abstract:} We study elliptic
    operators in periodic media and their spectral properties when the
    medium is perturbed. Under symmetry assumptions, we show that,
    under a sign condition, along boundaries and interfaces of the
    perturbed periodic medium, there exist modes that are localized in
    the bulk direction. We determine the corresponding eigenvalues
    that lie in spectral gaps of the bulk medium and determine their
    dependence on the tangential Floquet parameter. This allows us to
    calculate the local direction of the eigenvalue curve, which is
    the local contribution to a topological invariant, the spectral
    flow.
    
    \vskip2mm {\bf Keywords:} perturbation of periodic operators; band
    gap; surface mode; topological insulator

    \vskip2mm
    {\bf MSC:} 35P05, 47A25, 47F05, 78A40

    
  \end{minipage}
\end{center}

\vskip0mm

\section{Introduction}

This contribution is devoted to the spectral analysis of differential
operators in periodic media. We study periodic media with boundaries
and operators that are periodic on two sides of an interface, but that
are not periodic in the whole space. Our methods are more general, but
we apply them to additive perturbations of a Schrödinger operator. In
dimension $d\ge 2$, denoting the strength of the perturbation by
$\eps \ge 0$, our main interest is the study of the operator
\begin{equation}
  \label{eq:mPeps}
  \mP_\eps := - \Delta_{\R^d} + \mV + \eps\, \mW\qquad\text{ with }
  \qquad \mW := -i (\mA\cdot \nabla + \nabla\cdot \mA)\,,
\end{equation}
where $\mV\in L^\infty(\R^d, \R)$ is a potential, and the perturbation
is prescribed by $\mA\in L^{\infty}(\R^d, \R^d)$.  Both $\mV$ and
$\mA$ have periodicity properties, but $\mA$ has other symmetries than
$\mV$. In this sense, $\mP_\eps$ is a symmetry-breaking small
perturbation of $\mP_0$.  We apply our methods also to another family
of operators, namely
\begin{equation}
  \label{eq:cPeps}
  \cP_\eps := - \Delta_{\R^d} + \mV + \eps\, \cW
  \quad\text{ with }\quad
  \cW \in L^\infty(\R^d,\R)\,.
\end{equation}

A vast body of literature is concerned with perturbed Schrödinger
operators with periodic potentials such as $\mP_\eps$ and $\cP_\eps$;
we describe some of the literature below.  Our interest is to
complement the recent results of \cite {Drouot-2019p} with a new
method and new results, following quite closely the established
notation. We emphasize an important difference: In the above work,
just as in related publications such as \cite {Drouot-Weinstein-2020},
\cite {Drouot-2019c}, or \cite {LeeWeinsteinZhu-2019}, the authors
investigate an adiabatic connection between two differently perturbed
media. Here, instead, we are interested in sharp transitions as they
are also considered in \cite {Drouot-2021}. We use and expand methods
of \cite {Schweizer-Edge-mode-2026}.

Our guiding objective is to study the spectral properties of
$\mP_\eps$ and $\cP_\eps$ in a half-space
$\DD_+ = \{ x\in \R^d\,|\, \nu\cdot x >0\}$ for some $\nu\in \R^d$.
When a Floquet-Bloch decomposition is performed in the transversal
directions with a Floquet-Bloch parameter $\tau\perp v_1$, the problem
is reduced to semi-infinite cylinders in $\R^d$, see $\Omega_+$ in
\eqref {eq:domain-Omega} below. A well-known phenomenon, related to
the integer quantum Hall effect, is that a surface-mode (or
interface-mode or edge-mode) can appear along the boundary or
interface. We are using perturbative methods and investigate the
vicinity of a Dirac point with wave number $\xi$ and eigenvalue
$\lambda_0$ of the unperturbed periodic operator.

The spectral flow is an index that is related to the medium and the
perturbation. It is defined through the surface-modes: Upon varying
the Floquet-parameter $\tau$, one counts how many eigenvalues move
from the spectral band above $\lambda_0$ to the spectral band below
$\lambda_0$. Our methods allow to calculate, locally in the vicinity
of the Dirac point, the spectral flow index. The methods cover a wide
range of operators, arbitrary dimension, and a variety of symmetry
properties.

\subsection{Mathematical description of the spectral problems}

We start with a description of the general setting. Later on, we will
introduce the 2D-honeycomb geometry, which serves as a guiding
example.

\paragraph{Geometry.} We use a basis $v_1,v_2,...,v_d$ of $\R^d$ in
dimension $d \ge 2$.  The periodicity cell is
$Y := (0,1)\, v_1 \oplus ... \oplus (0,1)\, v_d$, one side of it is
given by $\Sigma := (0,1)\, v_2 \oplus ... \oplus (0,1)\, v_d$, we
regard $\Sigma$ as a transversal periodicity cell.  We are interested
in the case that $\Gamma := \R v_2 + ... + \R v_d = \R \Sigma$
describes an interface inside the domain $\DD := \R^d$ (different
coefficients are used on the two sides of $\Gamma$), and in the case
that $\Gamma$ is the boundary of the domain, namely of
\begin{equation}
  \DD_+ := \{ r v_1 + \tilde x \mid  r \in (0,\infty)\,,
  \tilde x\in \Gamma \}\,.
  \label{eq:domain-DD}
\end{equation}
A Floquet-Bloch decomposition transforms problems on $\DD$ or $\DD_+$
to problems on $\Omega_\infty := \R\, v_1\oplus\Sigma$ or
\begin{equation}
  \Omega_+ := \{ r\, v_1 + \tilde x \mid  r\in (0,\infty)\,,\ \tilde
  x\in \Sigma\}\,.
  \label{eq:domain-Omega}
\end{equation}
We use the symbol of the direct sum and write
$\Omega_+ = (0,\infty)\, v_1\oplus\Sigma$ to emphasize that each
element $x\in\Omega_+$ has a unique decomposition as
$x = r\, v_1 + \tilde x$ with $\tilde x\in \Sigma$.  The set
$\Omega_- := (-\infty,0)\, v_1\oplus\Sigma$ is defined accordingly.

\paragraph{Function spaces.} We interpret $\mP_\eps$ as an operator
that acts on functions on cylindrical domains. We are interested in
the following two settings:
\begin{description}
\item[{[S1]}] semi-infinite waveguide
  $\Omega_+= (0,\infty)\, v_1 \oplus \Sigma$
\item[{[S2]}] doubly infinite waveguide
  $\Omega_\infty = (-\infty,\infty)\, v_1 \oplus \Sigma$
\end{description}
In setting [S1] we study $\mP_\eps$ and $\cP_\eps$ on the domain
$\Omega_+ = (0,\infty)\, v_1\oplus \Sigma$ and use the natural Neumann
boundary condition along $\Sigma$.  In setting [S2] we study the
domain $\Omega_\infty = (-\infty,\infty)\, v_1\oplus \Sigma$ and consider
operators $\mP_\eps$ and $\cP_\eps$ that have different coefficients
in the parts $\Omega_+$ and $\Omega_-$.

We say that a function $u\in H^1(\Omega_\infty)$ is $\Sigma$-periodic when
the periodic extension of $u$ to $\DD = \R^d$, defined by the
requirement $u(x + v_\ell) = u(x)$ for every $x\in \DD$ and every
$\ell\ge 2$, is locally of class $H^1$. This allows us to introduce
\begin{equation}
  \label{eq:H1per}
  H^1_\#(\Omega_\infty) = \{ u\in H^1(\Omega_\infty) \mid u \text{ is $\Sigma$-periodic} \}\,.
\end{equation}
The same construction can be done for halfspaces and defines
$H^1_\#(\Omega_+)$.

In order to study waves that travel along the interface
$\Gamma = \R\Sigma$, we study tangential Floquet parameters. For
$\tau\in \R^d$, the space of $\tau$-quasiperiodic functions is
\begin{equation}
  \label{eq:H1tau}
  H^1_\tau(\Omega_\infty) := \{ x \mapsto u(x) e^{i \tau\cdot x} \mid u\in
  H^1_\#(\Omega_\infty)\}\,.
\end{equation}
Once more, $H^1_\tau(\Omega_+)$ is defined analogously.

\paragraph{The operator $\mP_\eps$.} The operators in setting [S1] are
given, with parameters $\eps$ and $\tau$, by
\begin{align}
  \label{eq:mP-operator}
  &\mP_\eps : H^1_\tau(\Omega_+) \to (H^1_\tau(\Omega_+))'\,,\quad
    \phi\mapsto \mP_\eps(\phi)\,,\\
  &\la \mP_\eps(\phi) , \fhi\ra
    = \int_{\Omega_+} \left\{ \nabla \phi\cdot \nabla\bar\fhi
    + \mV\, \phi\,\bar\fhi
    - i\eps\, \mA\cdot \nabla \phi\ \bar\fhi
    + i\eps\,  \phi \mA\cdot\nabla\bar\fhi \right\}\,.
\end{align}
Note that we encoded a Neumann condition for $\phi$ along $\Sigma$
since we, loosely speaking, integrated by parts without boundary
integral; formally, we encoded the condition
$\nu\cdot (\nabla \phi + i\eps \mA \phi) = 0$ on $\Sigma$, where $\nu$
is a normal vector on $\Sigma$. With this choice, the problem is
self-adjoint.

In setting [S2], the operator $\mP_\eps$ is defined exactly in the
same way, we just replace everywhere $\Omega_+$ by $\Omega_\infty$.  We then
demand $\mA(x) = \mA_+(x)$ for $x\in \Omega_+$ and
$\mA(x) = \mA_-(x) = -\mA_+(x)$ for $x\in \Omega_-$.

Our aim is to determine the spectral properties of the operator
$\mP_\eps$ for small $\eps>0$. We use the identity operator as
mass-operator, which means that the spectral problem reads
$\mP_\eps(\phi) = \lambda \phi$ for $\phi\in H^1_\tau(\Omega_+)$ and
$\lambda\in \C$. The equation in setting [S2] is nothing but
\begin{equation}
  \label{eq:mP-spectral}
  \int_{\Omega_\infty} \left\{ \nabla \phi\cdot \nabla\bar\fhi
    + \mV\, \phi\,\bar\fhi
    - i\eps\, \mA\cdot \nabla \phi\ \bar\fhi
    + i\eps\, \phi\, \mA\cdot \nabla\bar\fhi \right\}
  = \lambda \int_{\Omega_\infty} \phi\,\bar\fhi
  \quad\forall \fhi\in H^1_\tau(\Omega_\infty)\,.
\end{equation}
Of particular interest are eigenvalues $\lambda\in \R$. Eigenvalues
are numbers $\lambda\in \C$ such that \eqref {eq:mP-spectral} has a
nontrivial solution $\phi\in H^1_\tau(\Omega_\infty)$. The problem is
self-adjoint, hence all eigenvalues are real.

\paragraph{The operator $\cP_\eps$.} The other operator of interest is
$\cP_\eps$, it is defined with a perturbation that does not involve
derivatives.  The spectral problem $\cP_\eps(\phi) = \lambda \phi$ for
$\phi\in H^1_\tau(\Omega_+)$ in setting [S1] reads
\begin{equation}
  \label{eq:cP-spectral}
  \int_{\Omega_+} \left\{ \nabla \phi\cdot \nabla\fhi
    + \mV\, \phi\,\fhi
    + \eps\, \cW\, \phi\, \fhi \right\}
  = \lambda \int_{\Omega_+} \phi\,\fhi
  \qquad\forall \fhi\in H^1_\tau(\Omega_+)\,.
\end{equation}
In setting [S2], we use the domain $\Omega_\infty$ and demand $\cW = \cW_+$
in $\Omega_+$ and $\cW = \cW_- = -\cW_+$ in $\Omega_-$.  The spectral
analysis can be performed in both settings, [S1] and [S2].

\paragraph{Dirac point of $\mP_0$.}

We investigate the vicinity of a Dirac point of $\mP_0$. We note that
the unperturbed problems coincide, $\mP_0 = \cP_0$, hence the
discussion of the unperturbed problem is independent of the choice of
the operator family. A Dirac point is given by a quasiperiodicity
moment $\xi\in \R^d$ and an energy level $\lambda_0\in \R$ with the
property that the (unperturbed) problem $\mP_0 \phi = \lambda_0 \phi$
has an (at least) two-dimensional space of $\xi$-quasiperiodic
solutions.  This problem can be considered on the periodicity cell
$Y$. Below, we will always demand that the space of
$\xi$-quasiperiodic solutions (for the eigenvalue $\lambda_0$) has
dimension $2$; we denote the two basis functions as $\Phi_1$ and
$\Phi_2$ and write them as $\Phi_1(x) = V_1(x) e^{i\xi\cdot x}$ and
$\Phi_2(x) = V_2(x) e^{i\xi\cdot x}$, where $V_1$ and $V_2$ are
$Y$-periodic.

Our aim is to study the perturbed system in the vicinity of the Dirac
point. Let us give the precise assumptions and definitions.

\begin{definition}[Admissible and non-degenerate Dirac points]
  A Dirac point is given by a pair $(\xi,\lambda_0)$ with
  $\xi\in \R^d$ and $\lambda_0\in \R$ such that $\lambda_0$ is an
  eigenvalue of the operator $\mP_0$ in the space of
  $\xi$-quasiperiodic functions on the periodicity cell $Y$. We say
  that $(\xi,\lambda_0$) is admissible when the corresponding
  eigenspace has the dimension $2$. We say that $(\xi,\lambda_0$) is
  non-degenerate when it is admissible and, additionally, the
  quadratic form $F$ on the eigenspace, defined in \eqref
  {eq:forms-F}, is nontrivial.

  We additionally assume that the unperturbed problem
  $\mP_0^+\phi = \lambda_0\phi$ on the doubly infinite waveguide
  $\Omega_\infty$ with quasiperiodicity
  $\phi(x+v_\ell) = e^{i\xi\cdot v_\ell}\phi(x)$ for every $\ell\ge 2$
  has no other quasiperiodic solutions.
\end{definition}

\begin{definition}[Spectral problem on cylindrical domains]
  \label {def:spectral-problem}
  Let $(\xi,\lambda_0$) be a non-degenerate Dirac point. For
  parameters $\tau\perp v_1$ and $\eps\ge 0$, we consider the
  following problem for $\mP_\eps$: Given a right-hand side
  $f\in L^2(\Omega_+)$ and $\lambda\in \R$ we look for
  $u\in H^1_\#(\Omega_+)$ such that
  \begin{equation}
    \label{eq:mP-spectral-tau}
    \begin{split}
      &\int_{\Omega_+} \left\{ \nabla (u e^{i \xi\cdot x} e^{i\eps \tau\cdot x}) \cdot
        \nabla(\bar\fhi e^{-i \xi\cdot x} e^{-i\eps \tau\cdot x}) + \mV\, u\,\bar\fhi
        - i\eps\, \mA\cdot \nabla (u e^{i \xi\cdot x} e^{i\eps \tau\cdot x})\
        (\bar\fhi e^{-i \xi\cdot x} e^{-i\eps \tau\cdot x})\right.\\
      & \left.  + i\eps\,  (u e^{i \xi\cdot x}
        e^{i\eps \tau\cdot x})\mA\cdot\nabla (\bar\fhi e^{-i \xi\cdot x} e^{-i\eps \tau\cdot x})
        - \lambda u\,\bar\fhi \right\} = \int_{\Omega_+} f\,(\bar\fhi e^{-i \xi\cdot x}
      e^{-i\eps \tau\cdot x})\quad\forall \fhi\in H^1_\#(\Omega_+)\,.
    \end{split}
  \end{equation}
  
  We say that $\lambda$ is in the {\em resolvent set} of the problem
  for $\eps$ and $\tau$ iff problem \eqref {eq:mP-spectral-tau} has a
  unique solution $u\in H^1_\#(\Omega_+)$ for all
  $f\in L^2(\Omega_+)$, and there holds an estimate
  $\| u \|_{L^2(\Omega_+)} \le C \| f \|_{L^2(\Omega_+)}$ for some
  $C = C(\eps,\tau,\lambda)$.

  We say that $\lambda$ is an {\em eigenvalue} of the problem for
  $\eps$ and $\tau$ iff problem \eqref {eq:mP-spectral-tau} has a
  nontrivial solution $u\in H^1_\#(\Omega_+)$ for $f=0$.
\end{definition}

\begin{figure}[t]\centering
  \includegraphics[width=0.99\textwidth,height=20mm]{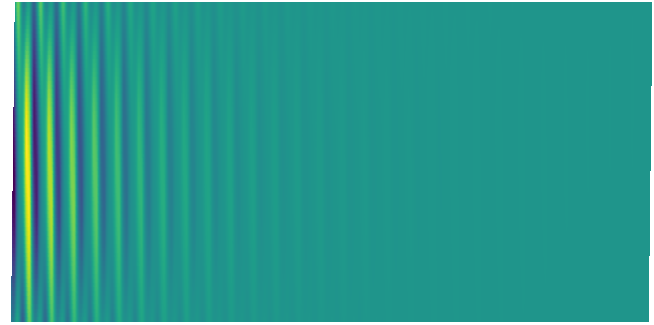}
  \caption{Numerical solution showing the edge mode for $\mP_\eps$ for
    $\eps = 0.15$ and $t = 0$, the eigenvalue is $12.47$. The
    horizontal axis is $x_1$, it runs from $0$ to $85$, the vertical
    axis is $x_2$, it runs from $0$ to $\sqrt{3}/2$. For the
    description of the numerics and further parameters, see Section
    \ref {sec.numerics}.}
  \label{fig:edge-mode}
\end{figure}

Our main theorem provides the existence of a curve of simple
eigenvalues. Additionally, the local spectral flow is determined: We
obtain whether the curve is going upwards or downwards.

\begin{theorem}[Curve of eigenvalues for the half-space problem]
  \label{thm:main}
  We consider the half-space problem for $\mP_\eps$ in dimension
  $d = 2$ with basis vectors $v_1$ and $v_2$ of the hexagonal lattice,
  a $Y$-periodic potential $\mV$ and a $Y$-periodic perturbation
  $\mA$, imposing that $\mV$ is even and $\mA$ is odd with respect to
  reflection across $\R v_2$. Let $(\xi,\lambda_0)$ be a
  non-degenerate Dirac point.  For $\eta_0, \eps_1, t_1 > 0$ we assume
  that the periodic operator $\mP_\eps^+$ for fixed $\tau$ with
  $| \tau | \le t_1$ has a spectral gap of width $2\eps\eta_0$ for
  every $\eps\in (0,\eps_1)$. We use basis functions $\Phi_1$ and
  $\Phi_2$ of the corresponding kernel such that the parameter
  matrices of \eqref {eq:matrices-eff}--\eqref {eq:matrices-eff-last}
  are $M = \id$ and $F$ and $G$ as in \eqref {eq:G-determined} for
  some $\rho>0$ and $g_0, g_*\in \R$.

  We assume $\Im(A_{1,2}) > 0$. Then, there exist $t_- < 0 < t_+$ and
  $\eps_0 > 0$ such that the following holds: For every
  $\eps \in (0,\eps_0)$, there exists a continuous curve
  \begin{equation}
    \label{eq:gamma-curve}
    \gamma_\eps : [t_-,t_+]\to \R\,,\qquad t\mapsto 
    \gamma_\eps(t) \in [\lambda_0 - \eps\eta_0, \lambda_0 +
    \eps\eta_0]\,,
  \end{equation}
  such that, for every $t\in [t_-,t_+]$, the real number
  $\gamma_\eps(t)$ is an eigenvalue of problem \eqref
  {eq:mP-spectral-tau} for $\tau = t \kappa_2$ in the sense of
  Definition \ref {def:spectral-problem}. The curve is uniquely
  determined and the eigenvalue is algebraically simple. There holds
  $(\gamma_\eps(t) - \lambda_0)/\eps \to \mu_t$ as $\eps\to 0$ for
  every $t\in [t_-,t_+]$, where $\mu_t = t\, (g_0 + g_*)\, \rho$. In
  particular, for small $\eps>0$ and $g_0 + g_* \neq 0$, the curve has
  the index
  \begin{equation}
    \sgn(\gamma_\eps(t_+) - \gamma_\eps(t_-))
    = \sgn(g_0 + g_*) \,.
    \label{eq:index-curve}
  \end{equation}

  When the assumption $\Im(A_{1,2}) > 0$ is violated, there are no
  eigenvalues in the spectral gap and the spectral flow index is zero.
\end{theorem}

\smallskip {\em Remarks.}  Relation \eqref {eq:index-curve} provides
that the local spectral flow in the vicinity of the Dirac point is
given by the sign of $g_0 + g_*$ when $\Im(A_{1,2}) > 0$ holds.  When
$\Im(A_{1,2}) \le 0$, the local spectral flow is zero.

\paragraph{Results in the other settings.}
The above theorem is formulated for setting (i), operator $\mP_\eps$
on the domain $\Omega_+$.  With the following alterations, Theorem
\ref {thm:main} remains valid in the other cases of interest:

\smallskip (ii) Operator $\mP_\eps$ on the domain $\Omega_\infty$. We demand
that $\mA_+$ is $Y$-periodic and has even symmetry. The coefficient
$\mA$ coincides with $\mA_+$ on $\Omega_+$ and with $-\mA_+$ on
$\Omega_-$. Then all statements remain valid, the matrix $A$ is
calculated from \eqref {eq:matrices-eff-last} for the coefficients
$\mA_+$, the assumption $\Im(A_{1,2}) > 0$ is replaced by
$A_{1,2}\neq 0$ and, for $a_0 := (A_{1,1} + A_{2,2})/2$, the condition
$|a_0| < | A_{1,2}|$ (the parameter $A_{1,2}$ is real under the even
symmetry assumption), and the index statement \eqref {eq:index-curve}
is replaced by
\begin{equation}
  \sgn(\gamma_\eps(t_+)-\gamma_\eps(t_-))
  = \sgn(g_0 - g_*\, a_0/A_{1,2} )\,.
  \label{eq:index-curve-mP-Omega}
\end{equation}
We note that the expression on the right is obtained in formula \eqref
{eq:non-invertible-red-dyn} for critical parameters.

\smallskip (iii) Operator $\cP_\eps$ on the domain $\Omega_+$. We
demand that $\cW$ has the periodicity properties and the odd
symmetry. Then all statements remain valid, including the index
statement \eqref {eq:index-curve}; the matrix $A$ is replaced by $\cA$
of \eqref {eq:matrices-eff-c}; this change regards only the condition
$\Im(\cA_{1,2}) > 0$.

\smallskip (iv) Operator $\cP_\eps$ on the domain $\Omega_\infty$. We demand
that $\cW_+$ is $Y$-periodic with even symmetry
and $\cW$ coincides with $\cW_+$ on $\Omega_+$ and with $-\cW_+$ on
$\Omega_-$. We assume that the spectral gap assumption is satisfied
for $\cW_+$ and $\cW_-$. Then all statements remain valid as in case
(ii) with $A$ replaced by $\cA$ of \eqref {eq:matrices-eff-c},
calculated for $\cW_+$. This regards the requirements $A_{1,2}\neq 0$
and $|a_0| < | A_{1,2}|$.

\begin{remark}[Conclusions regarding the total spectral flow]
  In this remark, we study the generic case that the real parameters
  of the conditions are non-vanishing.
  
  In setting (i), the sign in \eqref {eq:index-curve} is $+1$ in one
  of the two Dirac points and $-1$ in the other.  Indeed, when
  $\Phi_1$, $\Phi_2$ are the basis functions for $\xi^+$, then
  $\tilde\Phi_1(x) = \bar\Phi_2(x)$ and
  $\tilde\Phi_2(x) = \bar\Phi_1(x)$ are basis functions for
  $\xi^- = -\xi^+$.  For odd $\mA$ and $\cW$, when switching from
  $\xi^+$ to $\xi^-$, there holds: The signs of $g_*$, $g_0$, and
  $G_{1,2}$ are inverted, the sign of $\Im(A_{1,2})$ is inverted for
  $\mP_\eps$, and the sign of $\Im(A_{1,2})$ is not inverted for
  $\cP_\eps$.

  We conclude that, for $\mP_\eps$, the crossing of eigenvalues occurs
  in exactly one of the points $\xi^+$ and $\xi^-$. Instead, for
  $\cP_\eps$, the crossing of eigenvalues occurs either in both points
  or in none of them. In the first case, the direction of the curve is
  in opposite direction. In particular, for $\cP_\eps$, there is no
  total spectral flow, while for $\mP_\eps$ there is a total spectral
  flow index $+1$ or $-1$ (assuming that no crossings occur far from
  the Dirac points).
\end{remark}

\begin{remark}[On the proofs for settings (ii) and (iv)]
  \label{rem:settings-ii-iv}
  Sections \ref {sec.verification} and \ref {sec.strong-two-scale}
  provide justifications for setting (i).  Settings (ii) and (iv)
  require the following changes: (a) The bounded domains are
  $(-R,R)\, v_1\oplus\Sigma$, Theorem \ref {thm:hom} is used on
  $I = \R$ with the coefficients $\pm\mA_+$ and the limits
  $(\alpha,\beta)$ are then continuous at $r=0$. (b) The spectral gap
  must be assumed for both media, for $\mP_\eps^+$ and for
  $\mP_\eps^-$. (c) The kernel analysis is given by Lemma \ref
  {lem:nontriv-kernel} with the additional condition
  $|t\rho g_*| < |A_{1,2}|$ to satisfy $q_+q_- < 0$.
\end{remark}

\subsection{Outline, further literature and notation}

In this section we outline this work, compare with further literature
and add some remarks on notation.

\paragraph{Outline of this article.}
The short overview is: Section \ref {sec.homogen-rsd} uses the
homogenization method to derive the reduced spatial dynamics.
Sections \ref {sec.Simplified-rsd} and \ref {sec.nontrivial-kernels}
simplify the reduced spatial dynamics, the critical parameters are
determined.  Section \ref {sec.numerics} shows and discusses some
numerical results.  Sections \ref {sec.verification} and \ref
{sec.strong-two-scale} provide analytical justifications and the proof
of the main theorem.

\medskip Section \ref {sec.homogen-rsd}: Homogenization and reduced
spatial dynamics.  This process is independent of the setting
(half-waveguide or doubly infinite waveguide) and, structurally,
independent of the differential operator. We essentially perform
straightforward two-scale convergence calculations. 

Section \ref {sec.Simplified-rsd}: Simplification of the reduced
dynamics. This step of the analysis uses the symmetry properties that
are imposed in the specific problem.

Section \ref {sec.nontrivial-kernels}: Nontrivial kernels for the
reduced dynamics. This is another very simple and direct step of the
analysis. The ordinary differential equation with two complex unknowns
is analyzed and we ask for critical parameters for which the system
has a nontrivial kernel.

Section \ref {sec.verification}: Verification of the spectral
properties. The proof of the main statement on eigenvalues is
performed, using compactness properties of Section \ref
{sec.strong-two-scale}. These two sections transform the calculations
of Sections \ref {sec.homogen-rsd}--\ref {sec.nontrivial-kernels} into
a mathematical theorem.

\paragraph{Further literature.}

We discuss some of the literature, moving from closely related works
to the broader field.

\smallskip {\em 1.) Interface modes and honeycomb structures.}  One of
the foundational works in the field is \cite
{Fefferman-Lee-Weinstein-2016} by Fefferman, Lee-Thorp and Weinstein;
they analyze the Schrödinger operator in the honeycomb geometry with
regard to the existence of Dirac points, the opening of gaps and the
existence of topologically protected edge states.

We already discussed some of the closely related works that appeared
between 2019 and 2021, in this order: Edge states in perturbed
honeycomb geometry by Drouot in \cite {Drouot-2019p} and \cite
{Drouot-2019c}, Analysis of an operator of the form
$-\nabla\cdot A \nabla$ by Lee-Thorp, Weinstein, and Zhu in a similar
geometry \cite {LeeWeinsteinZhu-2019}, connections to physics are made
in \cite {Drouot-Weinstein-2020}, the microlocal analysis in order to
establish the bulk-edge correspondence was performed by Drouot in
\cite {Drouot-2021}.
  
All of the works \cite {Drouot-2019p}, 
\cite {Drouot-2019c}, 
\cite {Fefferman-Lee-Weinstein-2016}, 
\cite {LeeWeinsteinZhu-2019}, 
(and also \cite {Gontier-2022}) 
study an adiabatic connection between different media. The sharp
transition (which is also studied here), is considered in \cite
{Drouot-2021} and \cite {Schweizer-Edge-mode-2026}.

We already mentioned that our results are based on the reduced spatial
dynamics idea of \cite {Schweizer-Edge-mode-2026}, which uses
homogenization theory and allows edges and sharp transitions between
media. The (spectral) comparison of the original problem with an
ordinary differential equation in two complex dimensions is also one
of the crucial steps in other approaches; this is encoded with a Dirac
operator $\cD : L^2(\R ,\C^2) \to L^2(\R ,\C^2)$ in \cite
{Fefferman-Lee-Weinstein-2016} and \cite {Drouot-2019c} and related
works.

\smallskip {\em 2.) Other geometries and background of the setting.}
As one of the classical works in this field, with focus on topology
and indices, we mention \cite {Hatsugai-PhysRevLett-1993}.

Regarding the existence of Dirac points, we refer to Theorem 3.1 of
\cite {Drouot-Weinstein-2020}. Dirac points are generically present in
a potential $\mV$ with honeycomb symmetry.

In \cite {Hempel-K-2011}, the authors consider a Schrödinger equation
with a periodic potential and generate the perturbation of the medium
by shifting the potential by $t\in [0,1]$ on the left half of the
domain, $\{ x_1 < 0\}$.  They derive the existence of surface states
in the spectral gaps.  A very similar setting is studied in \cite
{Gontier-2022}.

The bulk-edge correspondence is the main topic in the two
contributions \cite {Bal2019continuous} and \cite {Graf-Tauber-2018}
that describe the effect in a more abstract setting.

\smallskip {\em 3.) Related analysis of one-dimensional systems.}  The
bifurcation of topologically protected gap modes in a one-dimensional
system was thoroughly investigated in \cite
{Fefferman-Lee-Weinstein-2017}.  A similar setting is studied in \cite
{Drouot-Fefferman-Weinstein-2020}, where, among other aspects, it is
shown that all defect modes arise as bifurcations.

In \cite {Gontier-2020}, the author starts from the Schrödinger
equation with a periodic potential in one space dimension, a domain
wall is introduced with a smooth transition from the original
potential to a shifted potential. The author is interested in
different indices such as bulk index, Chern number, Edge index and
spectral flow, and he shows that all these indices coincide.

The background of much of the theory, Dirac points and spectral gap
opening and related topics, are thoroughly explained in \cite
{Lin-Zhang-2022}. This contribution discusses also the Zak phase, its
relation to parities of solutions.  It is shown that different bulk
indices enforce the existence of interface modes.

An interface can also support ground states in a nonlinear system, for
such an effect we refer to \cite {Dohnal-NPR-2013}.

\smallskip {\em 4.) Other related works.}  For related results on the
Helmholtz-equation in a thin-connections hexagonal domain see \cite
{Delourme-Fliss-2024}, related are ladder domains as in \cite
{Delourme-FJ-2017}.  Regarding the changes of the spectrum when
perturbations are located along an interface, we mention \cite
{Kirsch-Schweizer-spectral-gap-2025}.

\paragraph{Remarks on the notation.}

We are interested in the spectral properties of the operator
$\mP_\eps$ on $H^1_\tau(\Omega_\infty)$ or $H^1_\tau(\Omega_+)$ in dependence
of $\tau$ and the small parameter $\eps>0$.  The problem will always
be formulated on a fixed function space, either $H^1_\#(\Omega_\infty)$ or
$H^1_\#(\Omega_+)$, as made precise in Definition \ref
{def:spectral-problem}.

In both settings [S1] and [S2], we use operators $\mP_\eps^+$ and
$\cP_\eps^+$, the notation reminds us that, in the doubly infinite
case, the operator $\mP_\eps$ coincides with $\mP_\eps^+$ on the set
$\Omega_+$. We consider $\mP_\eps^+$ and $\cP_\eps^+$ always as
operators that are defined on all of $\Omega_\infty$, they have
$v_1$-periodic coefficients and do not include any boundary condition
on $\Sigma$.

When we say that $\phi$ is a distributional solution of, e.g.,
$\mP_\eps^+ \phi = \lambda \phi$ in $\Omega_+$, then $\phi$ is a
solution of the bulk equation and it satisfies the periodicity
properties along the lateral boundaries, but no boundary condition is
imposed at $\Sigma$.  None of the above-mentioned operators is ever
rescaled, the periodicity of all operators is always of order $1$.  We
always use the letter $u$ for solutions with periodicity conditions
(they are useful in analytical results when a single function space
must be used, and they are useful for numerics), and we use the letter
$\phi$ for quasiperiodic solutions, often related through
$\phi(x) = u(x)\, e^{i\xi\cdot x}$, but other quasiperiodicities also
occur.

We tried to follow standard notation as much as
possible. Nevertheless, slight changes are made; they are listed in
Table \ref {table:notation}.

\begin{table}[ht!]
  \centering
  \begin{tabular}{lll}
    &typical symbols\qquad\qquad & symbols here \\[2mm]
    small parameter &$\delta$ & $\eps$\\
    operators of interest &$\mP_{\delta}$, $\cP_{\delta}$ & $\mP_\eps$, $\cP_\eps$\\
    dual basis &$k_1$, $k_2$ & $\kappa_1$, $\kappa_2$\\
    quasiperiodicity in Dirac point &$\xi_*$ & $\xi$\\
    other Floquet parameters &$\zeta$ & $\xi + \eps\tau$\\
    eigenfunctions in Dirac point\qquad
    &$\phi_1$, $\phi_2$ & $\Phi_1 = V_1 e^{i\xi\cdot x}$, $\Phi_2 = V_2 e^{i\xi\cdot x}$\\
    &&$V_1$, $V_2$ are $Y$-periodic \\
  \end{tabular}
  \caption{The notation in the middle column is used in \cite
    {Drouot-2019c} and, with slight variations, in other related
    works. We use the notation of the last column.}
  \label{table:notation}
\end{table}

\subsection {Main example: The two-dimensional hexagonal lattice}
\label{ssec.2Dhex}

We start with the concept of the dual basis, which is independent of
the symmetries.

\paragraph{The dual basis.} The dual basis
$\kappa_1, ..., \kappa_d\in \R^d$ is defined by the relations
$\kappa_j\cdot v_\ell = \delta_{j,\ell}$ for all
$j,\ell\in \{1,...,d\}$.  It can be used to calculate coefficients in
a decomposition: An arbitrary point
$x = r v_1 + \tilde x\in \Omega_\infty = \R\, v_1\oplus \Sigma$ has the
$r$-value $r = \kappa_1\cdot x$.  Similarly, for an arbitrary vector
$x = r v_1 + \tilde x \in \Omega_\infty$ and
$\tau\in \R \kappa_2 + ... + \R \kappa_d = (\R v_1)^\perp$, there
holds
$\tau\cdot x = \tau\cdot (r v_1 + \tilde x) = \tau\cdot \tilde x$.

\paragraph{The hexagonal lattice.}  A possible description of the
two-dimensional hexagonal lattice in dimension $d=2$ is given by the
following choice:
\begin{equation}
  \label{eq:v1v2}
  v_1 := e_1 = \zvec{1}{0}\quad \text{ and }\quad
  v_2 := \frac12 \zvec{1}{\sqrt{3}}\,.
\end{equation}
The two vectors satisfy $|v_1| = |v_2| = 1$, they form a
$60^\circ$-angle, $v_1\cdot v_2 = 1/2$.  The vectors $v_1$ and $v_2$
define the periodicity cell, the parallelogram
$Y = (0,1)\, v_1 \oplus (0,1)\, v_2$.

\begin{figure}[ht]
  \centering
  \begin{tikzpicture}[scale = 1.8]

    \draw[->,gray] (-.8, 0.0) -- (1.5, 0.0);
    \draw[->,gray] (0.0, -.8) -- (0.0, 1.5);
    
    \node[] at (1.6, -.15) {$x_1$};
    \node[] at (0.2, 1.5) {$x_2$};
    
    \draw[->,thick] (0, 0.0) -- (1, 0.0);
    \draw[->,thick] (0, 0.0) -- (0.5, 0.866);
    
    \node[] at (1.02, -.15) {$v_1$};
    \node[] at (0.55, 0.99) {$v_2$};

    \draw[-,dashed] (1, 0.0) -- (0.5, 0.866);
    
    \draw[gray] (1, 0.0) -- (1.5, 0.866);
    \draw[gray] (0.5, 0.866) -- (1.5, 0.866);
  \end{tikzpicture}
  \hskip8mm
  \begin{tikzpicture}[scale = 1.8]
    
    \draw[->,gray] (-.5, 0.0) -- (1.5, 0.0);
    \draw[->,gray] (0.0, -.8) -- (0.0, 1.5);
    
    \node[] at (1.6, -.15) {$y_1$};
    \node[] at (0.2, 1.5) {$y_2$};
    
    \draw[->,thick] (0, 0.0) -- (1, -0.57735);
    \draw[->,thick] (0, 0.0) -- (0, 1.1547);
    
    \node[] at (1.2, -0.59) {$\kappa_1$};
    \node[] at (0.2, 1.2) {$\kappa_2$};
  \end{tikzpicture}
  \hskip8mm
  \begin{tikzpicture}[scale = 1.6]
    
    \draw[->,gray] (-1.2, 0.0) -- (1.5, 0.0);
    \draw[->,gray] (0.0, -.8) -- (0.0, 1.5);
    
    \node[] at (1.6, -.15) {$y_1$};
    \node[] at (0.2, 1.5) {$y_2$};
    
    \draw[->,thick] (0, 0.0) -- (-0.57735, 1);
    \draw[->,thick] (0, 0.0) -- (-0.57735, -1);
    \draw[->,thick] (0, 0.0) -- (1.1547,0);
    
    \node[] at (1.2, 0.2) {$2 \kappa_1 + \kappa_2$};
    \node[] at (-0.6, 1.2) {$-\kappa_1 + \kappa_2$};
    \node[] at (-0.6, -1.2) {$-\kappa_1 - 2 \kappa_2$};
  \end{tikzpicture}
  
  \caption{Left: The basis vectors $v_1$ and $v_2$ and the generated
    periodicity cell $Y$. Middle: The dual basis vectors $\kappa_1$
    and $\kappa_2$. Right: A sketch of three different linear
    combinations of $\kappa$-vectors. They are related to the
    positions of possible Dirac points for hexagonal symmetry,
    $\xi_1^+$, $\xi_2^+$ and $\xi_3^+$.}
  \label{fig:vvkk}
\end{figure}
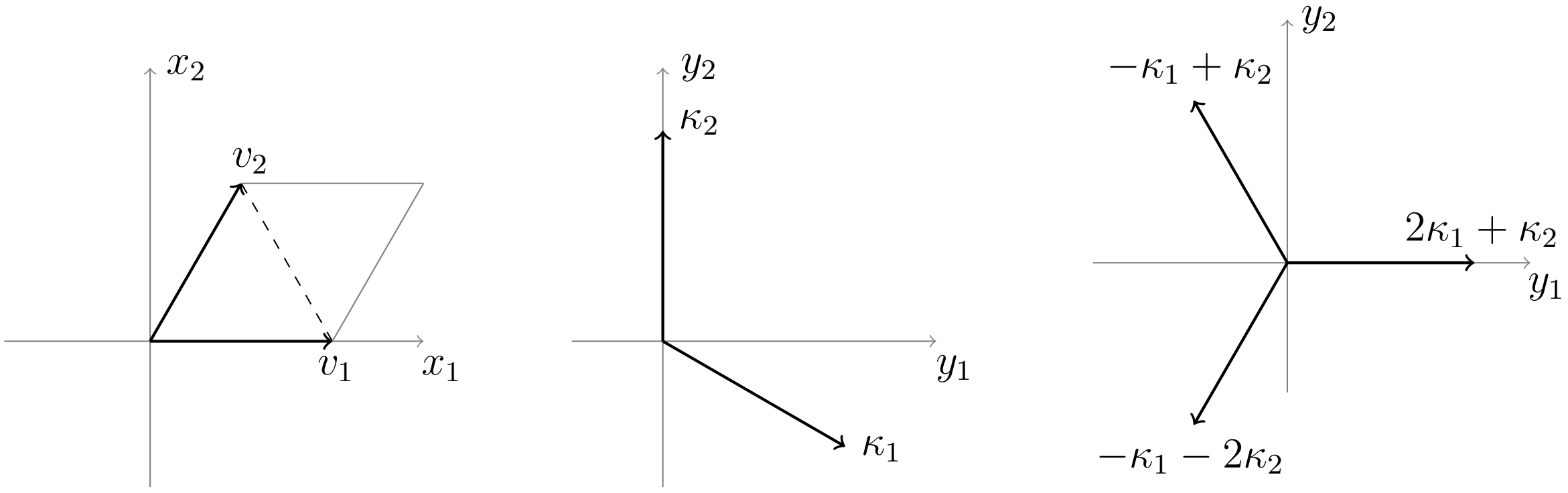

The dual basis, defined by
$\kappa_j\cdot v_\ell = \delta_{j,\ell}$ for all $j,\ell\in \{1,2\}$,
is given by
\begin{equation}
  \label{eq:k1k2}
  \kappa_1 = \frac{1}{\sqrt{3}} \zvec{\sqrt{3}}{-1}\quad \text{ and }\quad
  \kappa_2 = \frac{1}{\sqrt{3}} \zvec{0}{2}\,.
\end{equation}
The vectors satisfy $|\kappa_1|=|\kappa_2|= 2/\sqrt{3}$ and they form
a $120^\circ$-angle, $\kappa_1\cdot \kappa_2 = -|\kappa_1|^2/2$.  For
an illustration of $v_1, v_2, \kappa_1$ and $\kappa_2$, see Figure
\ref {fig:vvkk}.

Three functions with $Y$-periodicity on $\R^2$ are given by
\begin{equation}
  \label{eq:per-fcts}
  V_1(x) = e^{2\pi i\, (\kappa_1 + \kappa_2)\cdot x}\,,\qquad
  V_2(x) = e^{2\pi i\, \kappa_2\cdot x}\,,\qquad
  V_3(x) = 1\,.
\end{equation}
Indeed, evaluating $V_m(x+v_\ell)$, one can use
$\kappa_j\cdot (x+v_\ell) = \kappa_j\cdot x + \delta_{j,\ell}$ and
conclude with
$e^{2\pi i\, \kappa_j\cdot (x+v_\ell)} = e^{2\pi i\, \kappa_j\cdot
  x}$.

\begin{figure}[ht]
  \centering
  \begin{tikzpicture}[scale = 1.6]
    \filldraw[gray!19!white] (1.1547,0) -- (0.57735, 1) -- (-0.57735,
    1) -- (-1.1547,0) -- (-0.57735, -1) -- (0.57735, -1) -- cycle;

    \draw[->,gray] (-1.5, 0.0) -- (1.5, 0.0);
    \draw[->,gray] (0.0, -1.5) -- (0.0, 1.5);
    
    \node[] at (1.6, -.15) {$y_1$};
    \node[] at (0.2, 1.5) {$y_2$};
    
    \draw[->,thick] (0, 0.0) -- (-0.57735, 1);
    \draw[->,thick] (0, 0.0) -- (-0.57735, -1);
    \draw[->,thick] (0, 0.0) -- (1.1547,0);
    
    \node[] at (1.3, 0.2) {$\xi_1^+$};
    \node[] at (-0.6, 1.2) {$\xi_2^+$};
    \node[] at (-0.6, -1.2) {$\xi_3^+$};

    \filldraw[black!80!white] (0.57735, 1) circle (0.02);
    \filldraw[black!80!white] (0.57735, -1) circle (0.02);
    \filldraw[black!80!white] (-1.1547,0) circle (0.02);

    \node[] at (-1.3, 0.2) {$\xi_1^-$};
    \node[] at (0.69, -1.2) {$\xi_2^-$};
    \node[] at (0.73, 1.2) {$\xi_3^-$};

  \end{tikzpicture}\hspace*{9mm}
  \begin{minipage}[b]{0.5\linewidth}
    \includegraphics[width=0.99\textwidth,height=22mm]{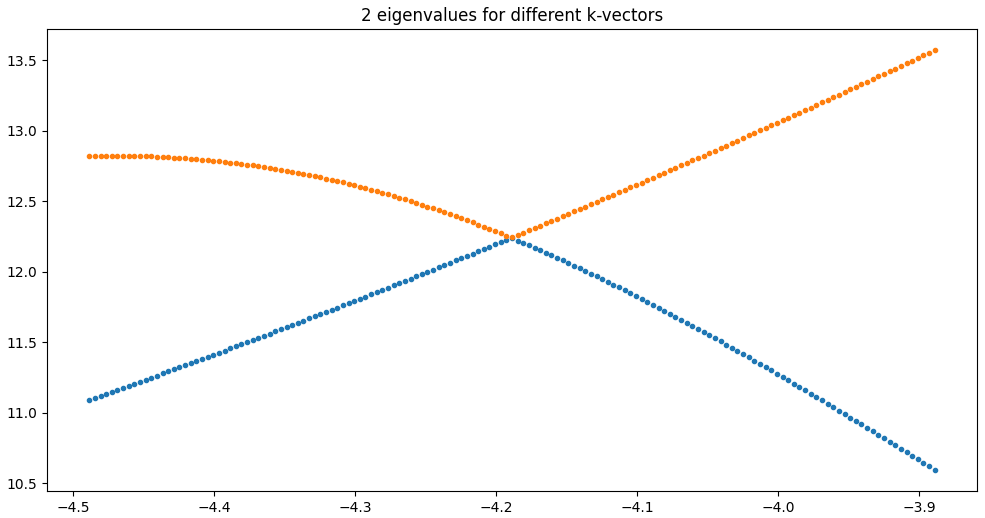}
    \includegraphics[width=0.99\textwidth,height=22mm]{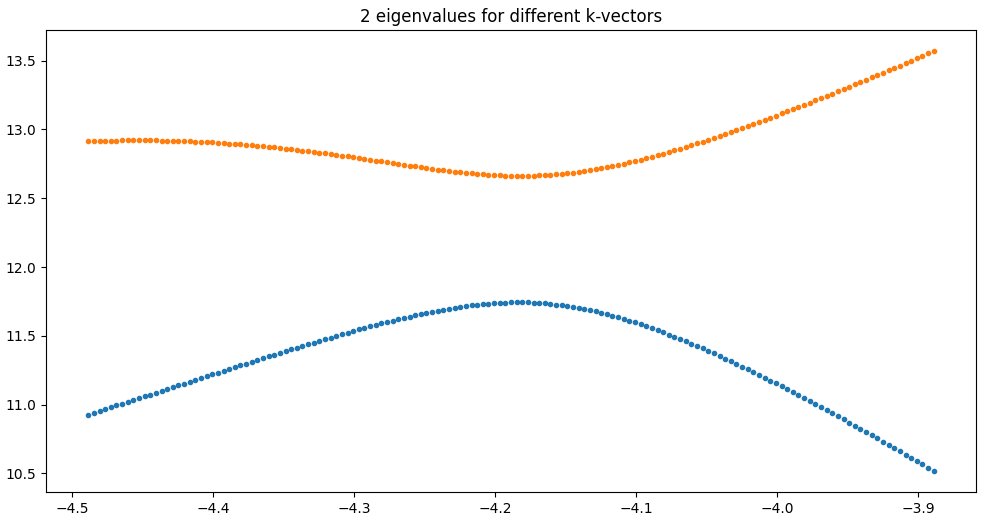}
  \end{minipage}
  
  \caption{Left: The convex envelope of the points $\xi_1^\pm$,
    $\xi_2^\pm$ and $\xi_3^\pm$, this hexagon can be used as Brillouin
    zone. Opposite sides are identified as they describe the same
    quasiperiodicity. The basis functions $\Phi_1$ and $\Phi_2$ chosen
    below are, for small potential, close to the planar wave in
    direction $\xi_1^+$ and $\xi_2^+$, respectively. In these
    directions, the $\kappa_1$-flux is maximized and minimized. Right:
    Two images of numerically calculated eigenvalues of $\mP_\eps$ on
    the periodicity cell $Y$ in dependence of $k_1$ near the Dirac
    point $\xi_1^-$, more precisely for $k_1$ from $-4\pi/3 - 0.3$ to
    $-4\pi/3 + 0.3$ while $k_2 = 0$ is kept fixed. Top: $\eps =
    0$. Bottom: $\eps = 0.15$. We see the opening of the spectral gap
    at the Dirac point.}
  \label{fig:Brillouin}
\end{figure}
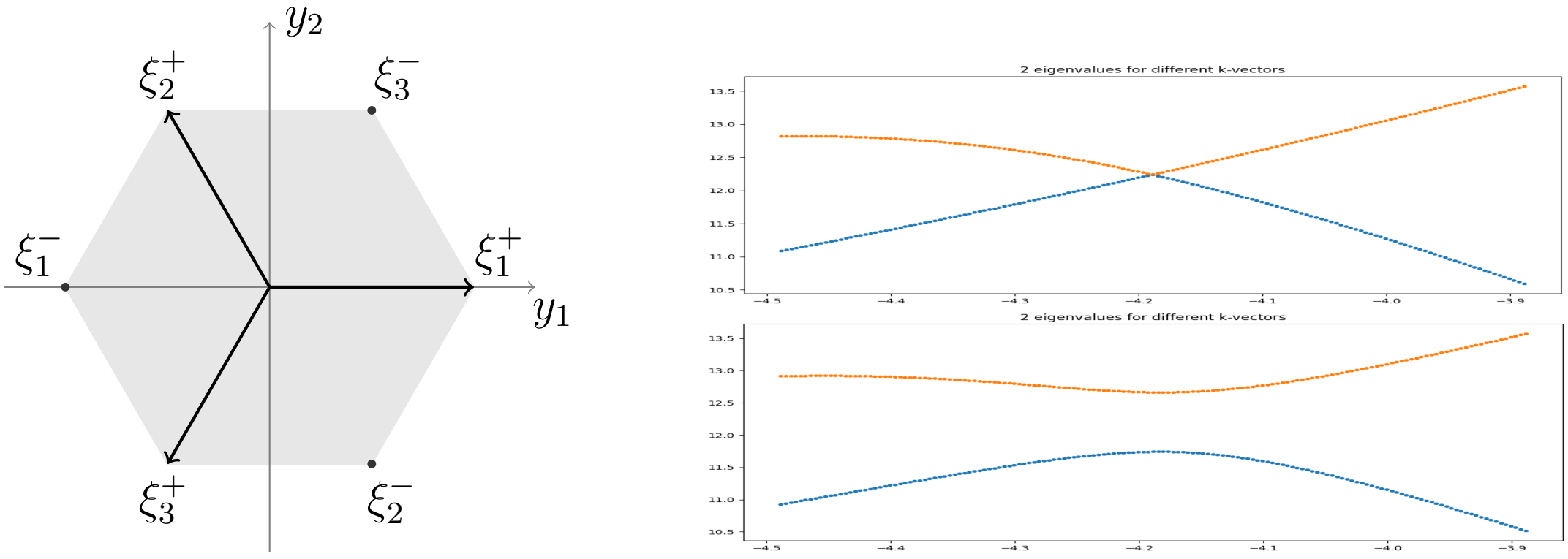

\smallskip Later on, we study Dirac points for the medium. We
introduce the six vectors
$\xi_1^\pm = \pm\frac{2\pi}{3}\, (2\kappa_1 + \kappa_2) =
\pm\frac{4\pi}{3} e_1$ and
$\xi_2^\pm = \pm\frac{2\pi}{3}\, (-\kappa_1 + \kappa_2)$ and
$\xi_3^\pm = \pm\frac{2\pi}{3}\, (-\kappa_1 - 2\kappa_2)$, see Figure
\ref {fig:Brillouin}.  We note that the three vectors $\xi_1^+$,
$\xi_2^+$ and $\xi_3^+$ all prescribe the same quasiperiodicity:
$\xi_n^+\cdot v_\ell - \xi_m^+\cdot v_\ell \in 2\pi \Z$ holds for all
$m,n\le 3$ and $\ell\le 2$. The same property holds for $\xi_1^-$,
$\xi_2^-$ and $\xi_3^-$. We can therefore identify two groups of
corners in Figure \ref {fig:Brillouin}.

\paragraph{Illustration in constant media.}
Let us make a choice of $\xi$ and impose the corresponding
quasiperiodicity requirement,
\begin{equation}
  \label{eq:xi}
  \xi := \xi_3^+ = \frac{2\pi}{3}\, (-\kappa_1 - 2 \kappa_2)\,,\quad
  u(x+v_\ell) = u(x) e^{i\xi\cdot v_\ell}\quad
  \forall x\in \R^2\,,\ \ell\in \{1,2\}\,.
\end{equation}
Functions with the quasiperiodicity $\xi$ can be obtained by
multiplying a periodic function with $e^{i\xi\cdot x}$. Using the
periodic functions of \eqref {eq:per-fcts}, we find
\begin{align}
  \label{eq:quasiper-fcts}
  \Phi_1(x)
  &= V_1(x) e^{i\xi\cdot x} = e^{(2\pi i/3)\, (2\kappa_1 + \kappa_2)\cdot x}
    = e^{i\xi_1^+\cdot x}\,,\\
  \Phi_2(x)
  &= V_2(x) e^{i\xi\cdot x} = e^{(2\pi i/3)\, (-\kappa_1 + \kappa_2)\cdot x}
    = e^{i\xi_2^+\cdot x}\,,
\end{align}
the third is
$\Phi_3(x) = V_3(x) e^{i\xi\cdot x} = e^{i\xi_3^+\cdot x}$.  The
functions $\Phi_j$ are all $\xi$-quasiperiodic and eigenfunctions of
$-\Delta_{\R^2}$. Additionally, they are eigenfunctions to the same
eigenvalue, namely
\begin{align*}
  \lambda_0
  = (2\pi/3)^2\, |2\kappa_1 + \kappa_2|^2
  = (2\pi/3)^2\, |-\kappa_1 + \kappa_2|^2
  = (2\pi/3)^2\, |-\kappa_1 - 2 \kappa_2|^2
  = \frac{16}{9} \pi^2\,.
\end{align*}
The equalities follow from the fact that there is an $120^\circ$-angle
between the dual vectors, $\kappa_1\cdot \kappa_2 = -|\kappa_1|^2/2$.

\smallskip We see that, for constant media with coefficients $1$, the
value $\lambda_0 = \frac{16}{9} \pi^2$ is an eigenvalue for the
quasimoment $\xi$ with a complex three-dimensional eigenspace, spanned
by the basis functions $\Phi_j$, $j \in \{ 1 , 2 , 3\}$.  For
non-constant media, the eigenspace has, in general, a smaller
dimension. When a rotational symmetry is satisfied by the
coefficients, this symmetry can enforce that the dimension is $2$.

\paragraph{Hexagonal symmetry.}

We say that a scalar function $f :\R^2\to \C$ satisfies the hexagonal
symmetry, when the following two conditions are satisfied: (i) The
periodicity $f(x+v_\ell) = f(x)$ holds for all $x\in \R^2$ and for all
$\ell\in \{1,2\}$, and (ii) The rotational invariance by $120^\circ$
is satisfied,
\begin{equation}
  \label{eq:f-rotation-inv}
  f(x) = f(Rx)\quad \forall x\in \R^2\,,\qquad
  R := \zvec{-1/2 & -\sqrt{3}/2}{\sqrt{3}/2 &-1/2}\,.
\end{equation}
We do not require the hexagonal symmetry of $\mV$ (or the
perturbations) in our main results.

\paragraph{Reflection symmetries.}
The reflection $S:\R^2\to \R^2$ with respect to the line $\R v_1$ is
given by $S :(x_1,x_2)\mapsto (x_1,-x_2)$. We will use another
reflection, namely $Q := R\circ S$; it describes a reflection along
the $60^\circ$-line given by $\R v_2$. We note that, when a periodic
medium is invariant under the symmetries $R$ and $S$, it is also
invariant under the symmetry $Q$. We will actually not exploit any
rotational symmetry in this work.

We say that $\mV$ has even symmetry when $\mV(x) = \mV(Q x)$ holds for
all $x\in \R^2$, odd symmetry is defined with a negative
sign. Accordingly, we say that $\cW$ has an odd symmetry when there
holds $\cW(x) = -\cW(Q x)$ for all $x\in \R^2$.  The vector valued
coefficient $\mA : \R^2\to \R^2$ is said to be even when
$\mA\circ Q = Q \mA$. It is odd, when $\mA\circ Q = - Q \mA$.

\section{Homogenization and reduced spatial dynamics}
\label{sec.homogen-rsd}

We keep the results of this section very general. In particular, the
dimension is $d\ge 2$ and $v_1, ..., v_d\in \R^d$ are a basis of
$\R^d$ with dual basis $\kappa_1, ..., \kappa_d$, the periodicity cell
is $Y = (0,1)\, v_1\oplus ... \oplus (0,1)\, v_d$. For a
quasiperiodicity moment $\xi\in \R^d$, we assume that two functions
$\Phi_1(x) = V_1(x) e^{i\xi\cdot x}$ and
$\Phi_2(x) = V_2(x) e^{i\xi\cdot x}$ are the basis of the kernel of
the unperturbed operator for $\lambda = \lambda_0$.  The potential
$\mV$ is $Y$-periodic in $\Omega_\infty$ and $\mA$ is $Y$-periodic in
$\Omega_+$ and in $\Omega_-$. Other symmetries are not exploited in
the homogenization process.

The methods are independent of the structure of the operator, we
illustrate the methods with the two operators $\mP_\eps$ and
$\cP_\eps$.

\subsection{Homogenization methods}

We use homogenization to determine the system of reduced spatial
dynamics that is connected to the operator $\mP_\eps$ near a Dirac
point. We use the rescaled domain $\Omega_\eps := \eps\Omega_+$ (and
$\eps\Omega_\infty$ for the whole-space problem), the periodicity cell $Y$
and the slow variable $r\in I := (0,\infty)$ (we set $I = \R$ for the
whole-space problem). Furthermore, let $\xi\in \R^d$ be the fixed
quasimoment. As two-scale convergence uses limit functions that are
periodic in the fast variable, we have to compensate the quasimoment
of the sequence and work with periodic solutions $u$ instead of
quasiperiodic solutions $\phi$.

We say that a sequence of functions $u^\eps(x) : \Omega_\eps\to \C$
two-scale converges weakly in thin domains to the two-scale limit
$u_0(r,y) : I\times Y\to \C$, and write
$u^\eps(x) \twoscaleto u_0(r,y)$, when, for every smooth test-function
$\fhi = \fhi(r, y) : I\times Y\to \C$ with bounded support, there
holds, for $x = r v_1 + \tilde x$ and $r = \kappa_1\cdot x$,
\begin{equation}
  \label{eq:two-scale}
  \frac1{\eps^{d-1}} \int_{\Omega_\eps} u^\eps(x)\,
  \fhi(\kappa_1\cdot x, x/\eps)\, dx
  \to \int_I \int_{Y} u_0(r, y)\, \fhi(r,y)\, dy\, dr\,.
\end{equation}
For the homogenization result, we assume that $u^\eps$ is bounded in
the sense that
\begin{equation}
  \frac1{\eps^{d-1}}  \int_{\Omega_\eps} |u^\eps(x)|^2\, dx\quad \text{ is bounded.}
  \label{eq:bdd}
\end{equation}
We note that this is a natural assumption for a function $u^\eps$ that
has typical values of order $1$ since the domain has the
cross-sectional volume $|\eps\Sigma| = \eps^{d-1}\, |\Sigma|$.

When we write an integral identity, we use the rescaled coefficient
functions $\mV_\eps(x) = \mV(x/\eps)$ and $\mA_\eps(x) = \mA(x/\eps)$.

We will exploit the following simple facts from homogenization
theory. When the sequence $u^\eps$ satisfies $u^\eps \twoscaleto u_0$
and $\eps\nabla u^\eps$ is bounded in the same sense as $u^\eps$,
i.e., satisfying \eqref {eq:bdd}, then
\begin{equation}
  \label{eq:two-scale-gradient}
  \eps\nabla u^\eps \twoscaleto \nabla_y u_0(r,y)\quad
  \text{and, accordingly,}\quad
  \eps (\mA_\eps\cdot\nabla u^\eps) \twoscaleto \mA(y)\cdot\nabla_y u_0(r,y)\,.
\end{equation}

\subsection{Reduced spatial dynamics for $\mP_\eps$}

Functions $u\in H^1_\#(\Omega_+)$ are rescaled to
$u^\eps(x) := u(x/\eps)$; the results are $\eps\Sigma$-periodic
functions $u^\eps:\Omega_\eps\to \C$. We consider a special right-hand
side: For a piecewise continuous function $g : \R \to \C$, recalling
that we always demand $x = r v_1 + \tilde x$ with
$\tilde x\in \Sigma$, $r = \kappa_1\cdot x$, we set
\begin{equation}
  \label{eq:hom-f}
  f_\eps(x) := \eps\, g(r) V_1(x/\eps) e^{i\xi\cdot x/\eps}\,.
\end{equation}

We are concerned with solutions $u^\eps\in H^1_\#(\Omega_\eps)$ of the
following problem, which is the rescaled version of \eqref
{eq:mP-spectral-tau}: For given $\xi\in \R^d$ and $\tau\perp v_1$,
there holds
\begin{equation}
  \label{eq:mP-hom-start-tau}
  \begin{split}
    &\int_{\Omega_\eps} \left\{ \eps^2\, \nabla (u^\eps e^{i\xi\cdot x/\eps} e^{i\tau\cdot x})
      \cdot  \nabla(\bar\fhi  e^{-i\xi\cdot x/\eps} e^{-i \tau\cdot x})
      + \mV_\eps\, u^\eps\,\bar\fhi\right.\\
    &\quad 
      - i\,\eps^2\, \mA_\eps\cdot \nabla (u^\eps e^{i\xi\cdot x/\eps} e^{i \tau\cdot x})\
      (\bar\fhi e^{-i\xi\cdot x/\eps} e^{-i \tau\cdot x})\\
    &\qquad \left.  + i\, \eps^2\,  (u^\eps e^{i\xi\cdot x/\eps}
      e^{i \tau\cdot x})\mA_\eps \cdot\nabla (\bar\fhi e^{-i\xi\cdot x/\eps} e^{-i \tau\cdot x})
      - \lambda_\eps  u^\eps\,\bar\fhi \right\}
    = \int_{\Omega_\eps} f_\eps\,(\bar\fhi e^{-i\xi\cdot x/\eps} e^{-i \tau\cdot x})
  \end{split}
\end{equation}
for all $\fhi\in H^1_\#(\Omega_\eps)$. In the homogenization theorem,
we also allow sequences $u^\eps$ that do not satisfy the boundary
condition on the right boundary; this is encoded by demanding \eqref
{eq:mP-hom-start-tau} for all $\fhi\in H^1_\#(\Omega_\eps)$ that
vanish along the right boundary.

We recall that $\mV_\eps$ is a rescaled potential and not a perturbed
potential. Likewise, the coefficient function $\mA_\eps$ is only
rescaled.

\begin{theorem}[Reduced spatial dynamics for $\mP_\eps$]\label{thm:hom}
  Let $(\xi,\lambda_0$) be an admissible Dirac point.  Let the pair
  $(V_1, V_2)$ of $Y$-periodic functions provide the orthonormal basis
  $(\Phi_1,\Phi_2)(y) = (V_1(y) e^{i\xi\cdot y}, V_2(y) e^{i\xi\cdot
    y})$ of the corresponding eigen\-space. Let $0>\eps\to 0$ and
  $\lambda_\eps \to \lambda_0$ be a sequence with
  $(\lambda_\eps - \lambda_0)/\eps \to \mu\in \R$.  Tangential
  Floquet-parameters are given by a sequence $\tau = t_\eps \tau_0$
  with $\tau_0 \perp v_1$ and $t_\eps \to t$ in $\R$. We consider the
  sequence $u^\eps$ of solutions to \eqref {eq:mP-hom-start-tau} with
  right-hand side $f_\eps$ of the form \eqref {eq:hom-f} for fixed
  piecewise continuous $g : \R\to \C$. We also permit sequences
  $u^\eps$ that do not satisfy the boundary condition on the right
  boundary. We assume that the sequence $u^\eps$ is bounded in the
  sense of \eqref {eq:bdd} with $\eps\nabla u^\eps$ bounded in the
  same way. Then, the following holds:
  \begin{enumerate}
  \item For a subsequence $\eps\to 0$, there exists a two-scale limit
    $u_0\in L^2(I\times Y, \C)$ in the sense of \eqref
    {eq:two-scale}.
    \label{item1}
  \item For two functions $\alpha, \beta \in L^2(I, \C)$, the
    two-scale limit has the form \label{item2}
    \begin{equation}
      \label{eq:u0-a-b}
      u_0(r, y) = \alpha(r) V_1(y) + \beta(r) V_2(y)
      \quad \text{ for a.e. } r\in I\,,\ y\in Y\,.
    \end{equation}
  \item The pair $(\alpha, \beta) \in L^2(I, \C^2)$ satisfies on $I$,
    in the weak sense, the ordinary differential equation
    \begin{equation}
      \label{eq:alpha-beta}
      i\, F \frac{\del}{\del r} \zvec{\alpha}{\beta}
      = - \mu\, M \zvec{\alpha}{\beta}
      + t\, G \zvec{\alpha}{\beta}
      - A \zvec{\alpha}{\beta}
      - M \zvec{g}{0}\,.
    \end{equation}
    The matrices in \eqref {eq:alpha-beta} are given by integrals over
    basis functions: For $\ell, j\in \{1,2\}$,
    \begin{align}
      \label{eq:matrices-eff}
      &F_{\ell,j} := 2 i \int_{Y} \Phi_j(y) \kappa_1\cdot \nabla_y \bar \Phi_\ell(y)\, dy\,,\qquad
        G_{\ell,j} := 2 i \int_{Y} \Phi_j(y) \tau_0\cdot \nabla_y \bar \Phi_\ell(y)\, dy\,,\\
      \label{eq:matrices-eff-M}
      &M_{\ell,j} := \int_{Y} \Phi_j(y) \bar \Phi_\ell(y)\, dy
        = \int_{Y} V_j(y) \bar V_\ell(y)\, dy\,,\\
      &A_{\ell,j} :=  i \int_{Y} \mA(y)\cdot \nabla_y \Phi_j(y)\, \bar \Phi_\ell(y)
        - \Phi_j(y)\, \mA(y)\cdot\nabla_y \bar \Phi_\ell(y)\, dy\,.
        \label{eq:matrices-eff-last}
    \end{align}
    The four matrices $F, G, A, M\in \C^{2\times 2}$ are Hermitian.
    \label{item3}
  \item In the semi-infinite case $I = (0,\infty)$, when
    $\Phi_1 + \Phi_2$ satisfies a (classical) homogeneous Neumann
    condition along $\Sigma$, the pair
    $(\alpha, \beta) \in L^2(I, \C^2)$ satisfies \eqref
    {eq:alpha-beta} with the boundary condition
    $(1, 1)\cdot F\cdot (\alpha(0),\beta(0))^T = 0$.
    \label{item4-bc}
  \end{enumerate}
\end{theorem}

{\em Remark:} We will see below that, for an appropriate choice of
basis functions $\Phi_1$ and $\Phi_2$, both $M$ and $F$ are diagonal.
The boundary condition of Item \ref {item4-bc} then reduces to
$\alpha(0) = \beta(0)$.

\begin{proof}
  {\em Item \ref {item1}.}  Classical compactness result of $L^2$ with
  respect to weak two-scale convergence.  One can apply the classical
  result of \cite {Allaire1992} to periodic copies of the thin domain
  in order to obtain the thin domain two-scale convergence.  More
  explanations on the argument are given in \cite
  {Schweizer-Edge-mode-2026}.
  
  \medskip {\em Item \ref {item2}.}  Let $\psi\in C_c^\infty(I,\R)$ be
  an arbitrary localization function and let $\phi : \R^d\to \R$ be an
  arbitrary smooth $Y$-periodic function.  We study \eqref
  {eq:mP-hom-start-tau} with the test-function
  $\fhi(x) := \psi(r) \phi(x/\eps)$ for $r = \kappa_1\cdot x$.  After
  inserting $\fhi$ in \eqref {eq:mP-hom-start-tau}, we multiply with
  $\eps^{-(d-1)}$, which essentially means that we divide by the
  volume of $\eps \Sigma$. The terms of order $\eps^0$ for $\eps\to 0$
  are
  \begin{equation}
    \label{eq:hom-0-T1}
    \begin{split}
      &\frac1{\eps^{d-1}} \int_{\Omega_\eps} \eps^2\,
      \nabla (u^\eps(x) e^{i\xi\cdot x/\eps} e^{i\tau\cdot x})\cdot
      \nabla (\bar\fhi(x) e^{-i\xi\cdot x/\eps} e^{-i\tau\cdot x})\, dx\\
      &\qquad  \to \int_0^\infty \int_{Y}
      \nabla_y (u_0(r,y) e^{i\xi\cdot y}) \cdot
      \nabla_y (\bar\phi(y) e^{-i\xi\cdot y})\ \psi(r)\,dy\,dr
    \end{split}
  \end{equation}
  and
  \begin{equation}
    \label{eq:hom-0-T2}
    \begin{split}
      &\frac1{\eps^{d-1}} \int_{\Omega_\eps} \left\{ \mV_\eps\,
        u^\eps\,\bar\fhi - \lambda_\eps u^\eps\,\bar\fhi \right\}\\
      &\qquad\qquad \to \int_I \int_{Y} \left[ \mV(y)
        u_0(r,y) - \lambda_0 u_0(r,y) \right]
      \bar\phi(y)\,\psi(r)\,dy\,dr\,.
  \end{split}
  \end{equation}
  The other terms vanish in the limit $\eps\to 0$. Since $\psi$ was
  arbitrary, we obtain, for almost every $r\in I$, the leading order
  equation for $u_0$ in the unit cell, namely
  \begin{equation}
    \label{eq:hom-0-order}
    \int_{Y} \nabla_y (u_0(r,y) e^{i\xi\cdot y})\cdot \nabla_y (\bar\phi(y) e^{-i\xi\cdot y})
    + \mV(y) u_0(r,y) \bar\phi(y) - \lambda_0 u_0(r,y) \bar\phi(y) \, dy = 0\,.
  \end{equation}
  This means that the $\xi$-quasiperiodic function
  $Y\ni y\to u_0(r,y) e^{i\xi\cdot y}$ is a solution of the
  unperturbed $\xi$-quasiperiodic problem
  $-\Delta_y \phi + \mV \phi = \lambda_0 \phi$.  The solution space of
  this problem is two-dimensional and spanned by
  $(\Phi_1,\Phi_2)(y) = (V_1(y) e^{i\xi\cdot y}, V_2(y) e^{i\xi\cdot
    y})$. We conclude that
  $u_0(r,y) = \alpha(r) V_1(y) + \beta(r) V_2(y)$ holds for some
  coefficients $\alpha(r), \beta(r)\in \C$ for almost every $r\in
  I$. This provides \eqref {eq:u0-a-b}.

  \medskip {\em Item \ref {item3}.}  The equations for $\alpha$ and
  $\beta$ must be derived from the terms of next order.  For an
  arbitrary function $\psi\in C_c^\infty(I,\R)$, we use
  $\fhi(x) := \psi(r) V_1(x/\eps)$ in \eqref {eq:mP-hom-start-tau},
  and multiply the equation with $\eps^{-d}$. In order to form limits,
  we must add and subtract terms that ensure boundedness of the
  integrals under consideration. We start with the integral that is
  the next order term related to \eqref {eq:hom-0-T1}.  The identity
  $r = \kappa_1\cdot x$ can be used to calculate the gradient
  $\nabla_x [\psi(r)] = \nabla_x [\psi(\kappa_1\cdot x)] =
  \psi'(r)\,\kappa_1$. We insert a (non-convergent) integral in order
  to have a bounded limit of the resulting expression.
  \begin{align*}
    &- \frac1{\eps^{d}} \int_{\Omega_\eps} \eps^2\,
      (u^\eps e^{i\xi\cdot x/\eps} e^{i\tau\cdot x})\,
      \Delta \left[
      \psi(r) \bar V_1(x/\eps) e^{-i\xi\cdot x/\eps} e^{-i\tau\cdot x}\right]\, dx\\
    &\qquad\qquad + \frac1{\eps^{d}} \int_{\Omega_\eps} \eps^2\,
      u^\eps(x) e^{i\xi\cdot x/\eps}\, \psi(r)\,
      \Delta \left[\bar V_1(x/\eps)e^{-i\xi\cdot x/\eps}\right] \, dx
      \displaybreak[2]\\
    &\quad = - \frac1{\eps^{d}} \int_{\Omega_\eps} \eps^2\, u^\eps(x)e^{i\xi\cdot x/\eps}
      e^{i\tau\cdot x}\, 2
      \nabla \left[ \psi(r) e^{-i\tau\cdot x}\right]\cdot
      \nabla \left[ \bar \Phi_1(x/\eps) \right]\, dx + O(\eps)\displaybreak[2]\\
    &\quad = \frac1{\eps^{d}} \int_{\Omega_\eps} \eps\, u^\eps(x)e^{i\xi\cdot x/\eps}\, 2
      \left[ - \psi'(r) \kappa_1\cdot \nabla_y \bar \Phi_1(x/\eps) 
      + \psi(r)\ i\tau\cdot \nabla_y \bar \Phi_1(x/\eps) \right]\, dx + O(\eps)\displaybreak[2]\\
    &\quad \to \int_I \int_{Y} u_0(r,y)e^{i\xi\cdot y}\, 2
      \left[ -\psi'(r) \kappa_1\cdot\nabla_y \bar \Phi_1(y)
      + \psi(r)\ i\tau\cdot \nabla_y \bar \Phi_1(y) \right] \, dy\, dr
      \displaybreak[2]\\
    &\quad = 2 \int_I \int_{Y} (\alpha(r) \Phi_1(y) + \beta(r) \Phi_2(y))
      \left[ -\psi'(r) \kappa_1\cdot\nabla_y \bar \Phi_1(y)
      + \psi(r)\ i\tau\cdot \nabla_y \bar \Phi_1(y) \right] \, dy\, dr
      \displaybreak[2]\\
    &\quad = i \int_I  \alpha(r) \psi'(r)\ F_{1,1}\,dr
      + \int_I  \alpha(r) \psi(r)\ t\, G_{1,1}\,dr\\
    &\qquad + i \int_I  \beta(r) \psi'(r)\ F_{1,2}\,dr
      + \int_I  \beta(r) \psi(r)\ t\, G_{1,2}\,dr\,.
  \end{align*}
  
  The second integral is the next order term related to \eqref
  {eq:hom-0-T2}. Once more, we insert an unbounded integral in order
  to have a bounded limit.
  \begin{align*}
    &\frac1{\eps^{d}} \int_{\Omega_\eps} \left\{ \mV_\eps\, u^\eps\,\psi \bar V_1(\cdot/\eps)
      - \lambda_\eps u^\eps\,\psi \bar V_1(\cdot/\eps) \right\}
    - 
    \frac1{\eps^{d}} \int_{\Omega_\eps} \left\{ \mV_\eps\, u^\eps\,\psi \bar V_1(\cdot/\eps)
      - \lambda_0 u^\eps\,\psi \bar V_1(\cdot/\eps) \right\}\\
    &\qquad
      = - \frac1{\eps^{d}} \int_{\Omega_\eps} \eps\mu\, u^\eps\,\psi \bar V_1(\cdot/\eps)\ +\ o(1)\\
    &\qquad
      \to  -\int_I \int_{Y} u_0(r,y)\, \mu\, \psi(r) \bar V_1(y)\, dy\, dr
      \displaybreak[2]\\
    &\qquad = - \int_I  \alpha(r) \psi(r)\ \mu
      \int_{Y} V_1(y) \bar V_1(y)\, dy\, dr 
      - \int_I  \beta(r) \psi(r)\ \mu
      \int_{Y} V_2(y) \bar V_1(y)\, dy\, dr\\
    &\qquad = - \int_I  \alpha(r) \psi(r)\ \mu M_{1,1}\,dr
      - \int_I  \beta(r) \psi(r)\ \mu M_{1,2}\,dr\,.
  \end{align*}

  The two inserted terms (second integrals on the left-hand sides of
  the two calculations) add to zero as
  $\bar\Phi_1(y) = \bar V_1 e^{-i\xi\cdot y}$ is an eigenfunction for
  eigenvalue $\lambda_0$ for $\eps = 0$ (we recall that $\mV_\eps$ is
  only rescaled).

  The remaining term on the left-hand side of \eqref
  {eq:mP-hom-start-tau} for $\fhi := \psi(r) V_1(x/\eps)$ and
  pre-factor $\eps^{-d}$ can be calculated with the properties \eqref
  {eq:two-scale-gradient}:
  \begin{align*}
    &J^\eps := i\, \frac1{\eps^{d}} \int_{\Omega_\eps} 
      \left\{ \eps^2\, \mA_\eps\cdot
      \nabla (u^\eps e^{i\xi\cdot x/\eps} e^{i\tau\cdot x})\ \psi \bar V_1
      e^{-i\xi\cdot x/\eps} e^{-i\tau\cdot x}\right.\\
    &\qquad\qquad\qquad\qquad\qquad\qquad \left.
      - \eps^2\,  (u^\eps e^{i\xi\cdot x/\eps} e^{i\tau\cdot x})\,
      \mA_\eps\cdot\nabla (\psi \bar V_1 e^{-i\xi\cdot x/\eps} e^{-i\tau\cdot x})
      \right\}\,dx\\
    &\to i\, \int_I \int_{Y}
      \left[ \mA(y)\cdot \nabla_y (u_0(r,y) e^{i\xi\cdot y})\,
      \bar V_1(y) e^{-i\xi\cdot y}\right.\\
    &\qquad\qquad\qquad\qquad\qquad\qquad \left.
      - (u_0(r,y) e^{i\xi\cdot y}) \mA(y)\cdot\nabla_y 
      (\bar V_1(y) e^{-i\xi\cdot y})   \right]
      \, \psi(r)\, dy\, dr
      \displaybreak[2]\\
    &= \int_I  \alpha(r) \psi(r)\ i
      \int_{Y} \left[ \mA(y)\cdot \nabla_y \Phi_1(y)\, \bar \Phi_1(y)
      - \Phi_1(y) \mA(y)\cdot \nabla_y\bar \Phi_1(y)\right]\, dy\, dr\\
    &\qquad  + \int_I  \beta(r) \psi(r)\ i
      \int_{Y} \left[ \mA(y)\cdot \nabla_y \Phi_2(y)\, \bar \Phi_1(y)
      - \Phi_2(y) \mA(y)\cdot \nabla_y\bar \Phi_1(y)\right]\, dy\, dr\\
    &= \int_I \alpha(r) \psi(r)\ A_{1,1}\, dr
      + \int_I \beta(r) \psi(r)\ A_{1,2}\, dr\,.
  \end{align*}

  Finally, we have to calculate the right-hand side of \eqref
  {eq:mP-hom-start-tau} for $\fhi(x) = \psi(r) V_1(x/\eps)$ and with
  pre-factor $\eps^{-d}$:
  \begin{align*}
    &\frac1{\eps^{d}} \int_{\Omega_\eps}
      f_\eps\,(\bar\fhi e^{-i\xi\cdot x/\eps} e^{-i \tau\cdot x})\,dx
      = \frac1{\eps^{d-1}} \int_{\Omega_\eps} g(r) V_1(x/\eps) e^{i\xi\cdot x/\eps}\,
      (\psi(r) \bar V_1(x/\eps) e^{-i\xi\cdot x/\eps} e^{-i \tau\cdot x})\,dx\\
    &\qquad = \frac1{\eps^{d-1}} \int_{\Omega_\eps} g(r) \psi(r)\, V_1(x/\eps)\,
      \bar V_1(x/\eps) e^{-i \tau\cdot x}\,dx\\
    &\qquad \to \int_I g(r) \psi(r) \int_{Y} V_1(y)\bar V_1(y)\, dy\, dr
      = \int_I g(r) \psi(r) M_{1,1} \, dr\,,
  \end{align*}
  where we have exploited $\tau\perp v_1$.

  \smallskip Combining the results, using that $\psi$ was arbitrary,
  we find
  \begin{equation}
    \label{eq:alpha-firstversion}
    i F_{1,1}\, \alpha'
    + i F_{1,2}\, \beta'
    = - \mu\, M_{1,1}\, \alpha
    - \mu\, M_{1,2}\, \beta
    + t G_{1,1}\, \alpha
    + t G_{1,2}\, \beta
    - A_{1,1}\, \alpha
    - A_{1,2}\, \beta
    - M_{1,1}\, g\,.
  \end{equation}
  This is the first line of system \eqref {eq:alpha-beta}.

  \smallskip Analogously, using $\fhi := \psi(r) V_2(x/\eps)$ as
  test-function, we obtain the second line of system \eqref
  {eq:alpha-beta}.

  \medskip An integration by parts shows
  $F_{\ell,j} = \overline{F_{j,\ell}}$; the calculation is performed
  in the proof of Lemma \ref {lem:F-M}. In particular, $F_{1,1}$ and
  $F_{2,2}$ are real and the mixed terms satisfy
  $F_{1,2} = \overline{F_{2,1}}$.  The same properties hold for $G$,
  $A$ and $M$: The four $2\times 2$-matrices $F$, $G$, $A$ and $M$ are
  Hermitian.

  \medskip {\em Item \ref {item4-bc}.} We recall that the proof of
  Item \ref {item3} was based on the choice
  $\fhi(x) := \psi(r) V_1(x/\eps)$ as test-function in \eqref
  {eq:mP-hom-start-tau}. This provided the first line of system \eqref
  {eq:alpha-beta}.

  We now consider the case that $\Phi := \Phi_1 + \Phi_2$ satisfies a
  homogeneous Neumann condition along $\Sigma$.  We use an arbitrary
  smooth cut-off function $\psi : [0,\infty)\to \R$ with compact
  support, not necessarily satisfying $\psi(0) = 0$. To show Item \ref
  {item4-bc}, we use $\fhi(x) := \psi(r)(V_1(x/\eps) + V_2(x/\eps))$
  as a test-function in \eqref {eq:mP-hom-start-tau} and repeat the
  calculations of Item \ref {item3}.

  In the treatment of the integral over gradients, we integrated by
  parts and did not write the boundary integral (we use the normal
  vector $-\kappa_1$)
  \begin{align*}
    B_\eps
    &:= \frac1{\eps^{d}} \int_{\eps\Sigma} \eps^2\,
      (u^\eps e^{i\xi\cdot x/\eps} e^{i\tau\cdot x})\,
      \kappa_1\cdot \nabla \left[
      \psi(r) \bar V_1(x/\eps) e^{-i\xi\cdot x/\eps} e^{-i\tau\cdot x}\right]\, dx\,.
  \end{align*}
  In the calculation of Item \ref {item3}, there holds $B_\eps = 0$ as
  $\psi$ has compact support in $(0,\infty)$.

  With the test-function
  $\fhi(x) = \psi(r)(V_1(x/\eps) + V_2(x/\eps))$, exploiting the fact
  that $V_j(x/\eps) e^{i\xi\cdot x/\eps} = \Phi_j(x/\eps)$, the
  boundary term reads
  \begin{align*}
    \tilde B_\eps
    &:= \frac1{\eps^{d}} \int_{\eps\Sigma} \eps^2\,
      (u^\eps e^{i\xi\cdot x/\eps} e^{i\tau\cdot x})\,
      \kappa_1\cdot \nabla \left[
      \psi(r) (\bar \Phi_1(x/\eps) + \bar \Phi_2(x/\eps)) e^{-i\tau\cdot x}\right]\, dx\,.
  \end{align*}
  The property
  $\kappa_1\cdot \nabla_y (\bar \Phi_1(y) + \bar \Phi_2(y)) = 0$ along
  the boundary $\Sigma$ implies $\tilde B_\eps \to 0$. We therefore
  obtain that the sum of the two lines of system \eqref
  {eq:alpha-beta} holds in the weak form even for test-functions
  $\psi$ with $\psi(0) \neq 0$. This provides
  $(1, 1)\cdot F\cdot (\alpha(0),\beta(0))^T = 0$ as claimed.
\end{proof}

\subsection{Reduced spatial dynamics for $\cP_\eps$}

\begin{theorem}[Reduced spatial dynamics for $\cP_\eps$]\label{thm:hom-cP}
  Theorem \ref {thm:hom} remains valid for the operator $\cP_\eps$,
  the effective ordinary differential equation for the pair
  $(\alpha, \beta) \in L^2(I, \C^2)$ reads for this operator
  \begin{equation}
    \label{eq:alpha-beta-c}
    i\, F \frac{\del}{\del r} \zvec{\alpha}{\beta}
    = -\mu\, M \zvec{\alpha}{\beta}
    + t\, G \zvec{\alpha}{\beta}
    - \cA \zvec{\alpha}{\beta}
    - M \zvec{g}{0}\,,
  \end{equation}
  where $F, M, G\in \C^{2\times 2}$ are as in \eqref
  {eq:matrices-eff}--\eqref {eq:matrices-eff-M} and $\cA$ is given by
  \begin{equation}
    \label{eq:matrices-eff-c}
    \cA_{\ell,j} :=  \int_Y \cW(y) V_j(y) \bar V_\ell(y)\, dy\,.
  \end{equation}
\end{theorem}

\begin{proof}
  The proof is exactly as that of Theorem \ref {thm:hom}, all steps
  remain valid with the same matrices $F$, $M$ and $G$.  The only
  difference is the perturbation, which appears in the number
  $J^\eps$. For the operator $\cP_\eps$, this term is changed into
  \begin{align*}
    J^\eps
    &:= \frac1{\eps^{d}} \int_{\Omega_\eps} 
    \eps\, \cW(x/\eps) u^\eps\ \psi \bar V_1\,dx\\
    &\to  \int_I \int_{Y}
      \cW(y) u_0(r,y)\, \psi(r) \bar V_1(y)\, dy\, dr
    \displaybreak[2]\\
    &= \int_I  \alpha(r) \psi(r)\ 
      \int_{Y} \cW(y) V_1(y) \bar V_1(y)\, dy\, dr\\
    &\quad + \int_I  \beta(r) \psi(r)\ 
      \int_{Y} \cW(y) V_2(y) \bar V_1(y)\, dy\, dr\,.
  \end{align*}
  Together with the analogous calculation for the test-function $V_2$,
  we obtain \eqref {eq:alpha-beta-c}.
\end{proof}

\section{Simplification of the reduced spatial dynamics}
\label{sec.Simplified-rsd}

\subsection{Basis functions that diagonalize $M$ and $F$}

Our first simplification regards a proper choice of basis
functions. The simplification of Lemma \ref {lem:F-M} is very general,
it does not depend on the concrete choice of a geometry, it is even
independent of the underlying dimension $d$ and of the dimension $m$
of the eigenspace.

\begin{lemma}[Diagonalizing $M$ and $F$ simultaneously]
  \label{lem:F-M}
  Let $(\xi,\lambda_0$) be a Dirac point, let $X$ be the corresponding
  space of $\xi$-quasiperiodic eigenfunctions on $Y$. Let $m\in \N$ be
  the dimension of $X$. For a vector $\kappa_1\in \R^d$, we consider
  the two sesquilinear forms $M: X\times X \to \C$ and
  $F: X\times X \to \C$, defined as
  \begin{align}\label{eq:forms-M}
    M(\phi,\psi) &:= \int_Y \phi\, \bar\psi\,,\\
    F(\phi,\psi) &:= 2i \int_Y \phi\, \kappa_1\cdot\nabla \bar\psi\,.
                   \label{eq:forms-F}
  \end{align}
  The form $M$ defines a scalar product and the form $F$ is
  Hermitian. Accordingly, we can choose a basis $\Phi_1, ..., \Phi_m$
  of $X$ such that $M$ and $F$ are both diagonal, more precisely: For
  eigenvalues $\lambda_1, ..., \lambda_m\in \R$, there holds
  \begin{align}
    M(\Phi_j, \Phi_\ell) = \delta_{j,\ell}\,,\qquad
    F(\Phi_j, \Phi_\ell) = \delta_{j,\ell} \lambda_j\,.
  \end{align}
\end{lemma}

\begin{proof}
  The form $M$ is the $L^2(Y)$ scalar product. Regarding $F$, we
  calculate with an integration by parts, exploiting
  $\xi$-quasiperiodicity of $\psi$ and $\phi$,
  \begin{align*}
    F(\psi,\phi)
    &= 2i \int_Y \psi\, \kappa_1\cdot\nabla \bar\phi
      = - 2i \int_Y \kappa_1\cdot\nabla \psi\, \bar\phi\\
    &= -2i\ \overline{\int_Y \kappa_1\cdot\nabla \bar\psi\, \phi}
      = \overline{2i \int_Y \kappa_1\cdot\nabla \bar\psi\, \phi}
      = \overline{F(\phi,\psi)}\,.
  \end{align*}
  This shows that $F$ is Hermitian. The simultaneous diagonalization
  is a standard result of linear algebra.
\end{proof}

\subsection{Simplification of $F$ exploiting symmetries}

From now on, we consider the specifics of the hexagonal lattice and
use the vector $\xi = \xi_3^+$ to represent the Dirac point.  We will
see that the symmetries simplify the reduced dynamics considerably.
Choosing basis functions $\Phi_1$ and $\Phi_2$ properly, we obtain
explicit formulas for the matrices $F$ and $G$ in terms of a parameter
$\rho>0$ and parameters $g_0, g_* \in \R$.  We exploit that the
potential $\mV$ has the $v_1$- and $v_2$-translational invariance and
the reflection symmetry $\mV\circ Q = \mV$.

\smallskip Using Lemma \ref {lem:F-M}, we can describe $F$ with a
single flux parameter $\rho>0$.

\begin{lemma}[Properties of the matrix $F$]
  \label{lem:simple-F}
  We consider the periodic medium with base vectors $v_1$ and $v_2$ in
  dimension $d = 2$ with the reflection symmetry $Q$.  Let
  $(\xi,\lambda_0$) be a non-degenerate Dirac point.  Then, there
  exists $\rho>0$ such that the two eigenvalues of $F$ are $+\rho$ and
  $-\rho$. We can choose corresponding eigenvectors as $\Phi_1$ and
  $\Phi_2 = \Phi_1\circ Q$. The diagonal matrix $F$ is given by
  $F_{1,1} = \rho = -F_{2,2}$.
\end{lemma}

\smallskip {\em Remark.}  The above lemma implies that the system of
reduced spatial dynamics \eqref {eq:alpha-beta} simplifies to
\begin{equation}
  \label{eq:alpha-beta-diag}
  i\,\rho \zvec{\alpha'}{-\beta'}
  = - \mu \zvec{\alpha}{\beta}
  + t\, G \zvec{\alpha}{\beta}
  - A \zvec{\alpha}{\beta}
  - \zvec{g}{0}\,.
\end{equation}

\begin{proof}
  Two eigenvalues $\lambda_1, \lambda_2\in \R$ can be found by
  maximizing and minimizing the quadratic form corresponding to $F$ on
  the unit sphere in $X$. Below, we will derive
  $\lambda_1 = -\lambda_2$. In order to obtain this result, we choose
  $\lambda_1$ as the eigenvalue with the larger absolute value. In the
  case that the absolute values are identical, we choose $\lambda_1$
  non-negative.  We note that $\lambda_1 = \lambda_2 = 0$ is not
  possible since the Dirac point is assumed to be non-degenerate,
  $F\not\equiv 0$.  We choose a normalized eigenfunction
  $\Phi = \Phi_1$ to the eigenvalue $\lambda_1$.

  We study the reflected function $\Psi := \Phi\circ Q$. Our aim is to
  show that $\Psi$ is an eigenfunction of $F$ with eigenvalue
  $-\lambda_1$.

  The function $\Psi$ is a solution of the eigenvalue equation by the
  $Q$-symmetry of the medium. We claim that $\Psi$ is also
  $\xi$-quasiperiodic (this implies $\Psi\in X$).  We choose the
  representation of the Dirac point with $Q\xi = \xi$.  For
  translations by the vector $v_2$ holds
  $\Psi(x+v_2) = \Phi(Qx+Qv_2) = \Phi(Qx+v_2) = \Phi(Qx) e^{i\xi\cdot
    v_2} = \Psi(x) e^{i\xi\cdot v_2}$.  Regarding translations by the
  vector $v_1$ we calculate
  $\Psi(x + v_1) = \Phi(Qx + Qv_1) = \Phi(Qx + v_2 - v_1) = \Phi(Qx)
  e^{i\xi\cdot (v_2-v_1)} = \Psi(x) e^{i\xi\cdot Q v_1} = \Psi(x)
  e^{i\xi\cdot v_1}$, where we used $Q^T\xi = Q\xi = \xi$ in the last
  equality.

  Evaluating the hermitian form $F$ in $\Psi$ provides
  \begin{align*}
    F(\Psi,\Psi)
    &= i \int_Y \Phi\circ Q\,
      (\kappa_1\cdot\nabla) \overline{\Phi\circ Q}
    = i \int_Y \Phi\circ Q\,
      [(Q^T \kappa_1)\cdot\nabla \overline{\Phi}]\circ Q\\
    &= i \int_{QY} \Phi\,
      [(Q \kappa_1)\cdot\nabla \overline{\Phi}]
     = i \int_{Y} \Phi\,
      [(Q \kappa_1)\cdot\nabla \overline{\Phi}]
      = - F(\Phi,\Phi)\,,
  \end{align*}
  where we used the translation invariance, the quasiperiodicity of
  $\Phi$ and $Q \kappa_1 = - \kappa_1$.  By our choice of $\Phi$, the
  right-hand side is $-\lambda_1$. We recall that $\lambda_1$ was
  chosen as the eigenvalue with the largest absolute value. The above
  calculation therefore provides: When $\Phi$ is maximizing the form
  $F$, then $\Psi$ is minimizing the form $F$. When $\Phi$ is
  minimizing the form $F$, then $\Psi$ is maximizing the form $F$. In
  both cases, the eigenvalues of $\Phi$ and $\Psi$ have the same
  absolute value and opposite sign. With $\rho := |\lambda_1| > 0$, we
  obtain all results with the choice $\Phi_2 = \Psi = \Phi\circ Q$.
\end{proof}

\subsection{Simplification of $G$ exploiting symmetries}

We now turn to the calculation of $G$. We note that, in the
two-dimensional setting, the condition $\tau\perp v_1$ implies
$\tau\in \R\, \kappa_2$; here, we use the canonical choice
$\tau = \kappa_2$. 

\begin{lemma}[Properties of the matrix $G$]\label{lem:simple-G}
  We consider the situation of Lemma \ref {lem:simple-F}, $\mV$ has
  the $Y$-periodicity and the reflection symmetry $Q$, the basis
  functions $\Phi_1$ and $\Phi_2$ diagonalize $F$ with eigenvalues
  $\pm\rho$ and satisfy $\Phi_2 =\Phi_1\circ Q$.  Then, for two real
  parameters $g_0, g_*\in \R$, the matrices have the form
  \begin{equation}
    \label{eq:G-determined}
    F = \rho\, \zvec{1 & 0}{0 &-1}\,,\qquad
    G = \rho\, \zvec{g_0 - 1/2 & g_*}{g_* &g_0 + 1/2}\,.
  \end{equation}
\end{lemma}

\begin{proof}
  The property $\Phi_1 = \Phi_2\circ Q$ implies also
  $\Phi_2 = \Phi_1\circ Q$ and we can calculate
  \begin{align*}
    \frac1{2i} G_{1,2}
    &= \int_{Y} \Phi_2\, \tau\cdot \nabla_y \bar \Phi_1
      = \int_{Y} \Phi_1\circ Q\ \tau\cdot
      Q^T\cdot \nabla_y \bar \Phi_2\circ Q\\
    &= \int_{Y} \Phi_1\circ Q\ (Q\cdot \tau)\cdot \nabla_y \bar \Phi_2\circ Q\\
    &= \int_{QY} \Phi_1\ (Q\cdot \tau)\cdot \nabla_y \bar \Phi_2\,.
  \end{align*}
  The difference $Q\tau - \tau$ is perpendicular to the
  $60^\circ$-line $\R\, v_2$, which means that it is some multiple of
  $\kappa_1$.  In fact, one can check that
  $\kappa_2 - Q \kappa_2 = (-1, 1/\sqrt{3}) = - \kappa_1$.  The above
  expression is vanishing when we replace $(Q\cdot \tau)$ by
  $\kappa_1$, since $F_{2,1}$ vanishes. This observation provides the
  identity $(*)$ below,
  \begin{align*}
    \frac1{2i} G_{1,2}
    &= \int_{QY} \Phi_1\  (Q\cdot \tau)\cdot \nabla_y \bar \Phi_2
      \stackrel{(*)}{=} \int_{QY} \Phi_1\  \tau\cdot \nabla_y \bar \Phi_2
      = \frac1{2i} G_{2,1}\,.
  \end{align*}
  We obtain $G_{1,2} = G_{2,1} = \overline{G_{1,2}}$, the two
  off-diagonal entries of the matrix $G$ are real.

  Regarding the diagonal entries of $G$, we calculate, using
  $\kappa_2 - Q \kappa_2 = - \kappa_1$ and $\tau = \kappa_2$ in the
  marked equality,
  \begin{align*}
    \frac1{2i} G_{1,1}
    &= \int_{Y} \Phi_1\, \tau\cdot \nabla_y \bar \Phi_1
      = \int_{Y} \Phi_2\circ Q\ \tau\cdot
      Q^T\cdot \nabla_y \bar \Phi_2\circ Q\\
    &= \int_{Y} \Phi_2\circ Q\ (Q\cdot \tau)\cdot \nabla_y \bar \Phi_2\circ Q\\
    &= \int_{QY} \Phi_2\ (Q\cdot \tau)\cdot \nabla_y \bar \Phi_2
      \stackrel{(*)}{=} \int_{QY} \Phi_2\ (\kappa_2 + \kappa_1)\cdot \nabla_y \bar \Phi_2\\
    &=  \frac1{2i} (G_{2,2} + F_{2,2})\,.
  \end{align*}
  This provides for the diagonal entries
  $G_{1,1} - G_{2,2} = F_{2,2} = -\rho$. We obtain the desired form of
  $G$ regarding the diagonal entries.
\end{proof}

From now on, we always use $\Phi_1$ and $\Phi_2$ as above.  The three
matrices $M$, $F$, and $G$ of the effective system are described by
three real parameters, $\rho\in \R_+$ and $g_0, g_*\in \R$.

\subsection{Properties of $A$ under symmetry assumptions on $\mA$}

We study two different symmetry assumptions for $\mA$. We will assume
an odd symmetry for the analysis of the half-waveguide and an even
symmetry for the full wave-guide with an interface.

\begin{lemma}[Properties of $A$ for an odd symmetry]
  \label{lem:prop-A-odd}
  We consider the situation of Lemma \ref {lem:simple-F}, let $\mV$
  have the $Y$-periodicity the even $Q$-symmetry, we choose the basis
  with $\Phi_2 = \Phi_1\circ Q$. Let the perturbation $\mA$ have the
  odd symmetry, $\mA\circ Q = -Q\mA$.  Then, the off-diagonal entries
  of $A$ are purely imaginary and there holds $A_{1,1} = - A_{2,2}$.
\end{lemma}

\begin{proof}
  We calculate
  \begin{align*}
    -i A_{1,2}
    &=  \int_{Y} \mA\cdot \nabla_y \Phi_2\ \bar \Phi_1
      - \mA \Phi_2\cdot \nabla_y \bar \Phi_1\\
    &=  \int_{Y} \mA\cdot \nabla_y (\Phi_1\circ Q)\ (\bar \Phi_2\circ Q)
      - \mA (\Phi_1\circ Q)\cdot \nabla_y (\bar \Phi_2\circ Q)\displaybreak[2]\\
    &=  \int_{Y} (Q \mA)\cdot (\nabla_y \Phi_1)\circ Q\ (\bar \Phi_2\circ Q)
      - (Q\mA) (\Phi_1\circ Q)\cdot (\nabla_y \bar \Phi_2)\circ Q\displaybreak[2]\\
    &=  \int_{QY} (Q \mA)\circ Q\cdot \nabla_y \Phi_1\ \bar \Phi_2
      - (Q\mA)\circ Q\ \Phi_1\cdot \nabla_y \bar \Phi_2\displaybreak[2]\\
    &=  - \int_{Y} \mA\cdot \nabla_y \Phi_1\ \bar \Phi_2
      - \mA\ \Phi_1\cdot \nabla_y \bar \Phi_2
      = i A_{2,1}\,.
  \end{align*}
  This provides $A_{1,2} = - A_{2,1} = - \overline{A_{1,2}}$, hence
  $A_{1,2}$ is purely imaginary.

  The calculation with $\Phi_2$ replaced by $\Phi_1$ in the first line
  provides $A_{1,1} = - A_{2,2}$.
\end{proof}

\begin{lemma}[Properties of $A$ for an even symmetry]
  \label{lem:prop-A-even}
  We consider the situation of Lemma \ref {lem:simple-F}, let $\mV$
  have the $Y$-periodicity the even $Q$-symmetry, we choose the basis
  with $\Phi_2 = \Phi_1\circ Q$. Let the perturbation $\mA$ have even
  symmetry, $\mA\circ Q = Q\mA$.  Then, the off-diagonal entries of
  $A$ are real and there holds $A_{1,1} = A_{2,2}$.
\end{lemma}

\begin{proof}
  The calculation of the proof of Lemma \ref {lem:prop-A-odd} can be
  repeated, the sign is inverted in the last line.  We find
  $A_{1,2} = A_{2,1} = \overline{A_{1,2}}$, which means that the
  off-diagonal entries are real.
  
  When the calculation is repeated with $\Phi_2$ replaced by $\Phi_1$
  in the first line, we find $A_{1,1} = A_{2,2}$.
\end{proof}

\begin{remark} With the chosen basis, the reduced spatial dynamics of
  \eqref {eq:alpha-beta-diag} reads
  \begin{equation}
    \label{eq:alpha-beta-diag-last}
    i\,\rho \zvec{\alpha'}{-\beta'}
    = - \mu \zvec{\alpha}{\beta}
    + t\,\rho \zvec{g_0 - 1/2 & g_*}{g_* &g_0 + 1/2} \zvec{\alpha}{\beta}
    - A \zvec{\alpha}{\beta} - \zvec{g}{0}\,.
  \end{equation}
  The matrix $A$ is determined by two real parameters. In the case of
  an odd symmetry of $\mA$ by $A_{1,1}$ and $a_{1,2} := \Im(A_{1,2})$.
  In the case of an even symmetry of $\mA$ by $A_{1,1}$ and $A_{1,2}$.
  \begin{equation*}
    \text { Odd symmetry: }
    A =   \zvec{A_{1,1} & i\, a_{1,2}}{-i\, a_{1,2} &-A_{1,1}}\qquad
    \text { Even symmetry: }
    A = \zvec{A_{1,1} & A_{1,2}}{A_{1,2} &A_{1,1}} \,.
  \end{equation*}
  The same structural properties hold for $A = \cA$ when the
  perturbation $\cW$ is considered.
\end{remark}

We recall the origin of the other parameters in equation \eqref
{eq:alpha-beta-diag-last}: $\rho>0$ is the flux parameter of the basis
functions $\Phi_1, \Phi_2$, the real number
$\mu = \lim_{\eps\to 0} (\lambda_\eps - \lambda_0)/\eps\in \R$
measures the distance from the Dirac eigenvalue, $t\in \R$ is the
tangential Floquet-parameter, the matrix $A$ is given by the
perturbation $\mA$. The function $g$ is the envelope function of the
right-hand side.

\section{Nontrivial kernels for the reduced spatial dynamics}
\label{sec.nontrivial-kernels}

In this section we analyze the properties of the reduced spatial
dynamics \eqref {eq:alpha-beta}, which was already simplified to the
form \eqref {eq:alpha-beta-diag}.  We collect averages of diagonal
entries in a parameter $p\in \R$, differences of diagonal entries
(divided by $2$) in a parameter $s\in \R$, and off-diagonal entries in
a parameter $q\in \C$. Dividing by $\rho\in \R$, we find the reduced
spatial dynamics in the form
\begin{equation}
  \label{eq:ode-alpha-hom-pq-vec}
  i \del_r \zvec{\alpha}{-\beta}
  = - \zvec{p + s& q}{\bar q & p -s}
  \zvec{\alpha}{\beta}
  - A_0 \zvec{g}{0}
\end{equation}
for $A_0 = 1/\rho$.  Equivalently, dividing by $i$ and changing the
signs in the second equation, we may write the system in two scalar
equations as
\begin{align}
  \label{eq:ode-alpha-hom}
  \alpha' &= \phantom{-} i p \alpha + i s \alpha + i q \beta + i A_0 g\,,\\
  \label{eq:ode-beta-hom}
  \beta' &= - i p \beta + i s \beta - i \bar q \alpha\,.
\end{align}
In our application, the parameters $p, s\in \R$ and $q\in \C$ are
given by
\begin{align}
  \label {eq:p-first}
  p &:= \mu/\rho - t g_0 +\, (A_{1,1} + A_{2,2})/(2\rho)\,,\\
  s &:= t/2\, +\, (A_{1,1} - A_{2,2})/(2\rho)\,,\\
  q &:= - t\, g_* + A_{1,2}/\rho\,.
  \label {eq:q-first}
\end{align}

\subsection{Setting [S1]: Boundary of a periodic medium}

We use once more the basis functions with $\Phi_2 = \Phi_1\circ Q$ and
$\Phi_1 = \Phi_2\circ Q$ for the Dirac point $\xi = \xi_3^+$. The
symmetry properties imply that
\begin{equation}
  \label{eq:Neumann-testfct}
  \Phi := \Phi_1 + \Phi_2\quad\text{ satisfies }\quad
  \Phi\circ Q = \Phi\,.
\end{equation}
We conclude that the function $\Phi$ satisfies a reflection symmetry
with respect to $\R v_2$; it therefore satisfies a homogeneous Neumann
condition along this line.  This observation allows us to use Item
\ref {item4-bc} of Theorem \ref {thm:hom}, which provides the boundary
condition
\begin{equation}
  \label{eq:bdry-cond-alpha-beta-rep}
  \alpha(0) = \beta(0)\,.
\end{equation}

We have to study the reduced dynamics \eqref
{eq:ode-alpha-hom}--\eqref {eq:ode-beta-hom}, with parameters
$p, s\in \R$ and $q\in \C$ on the half-axis $r \in (0,\infty)$ with
the boundary condition \eqref {eq:bdry-cond-alpha-beta-rep}.

\begin{lemma}[Conditions for a nontrivial kernel for edges]
  \label {lem:nontriv-kernel-edge}
  We consider the homogeneous system for the halfspace, \eqref
  {eq:ode-alpha-hom}--\eqref {eq:ode-beta-hom} with the boundary
  condition \eqref {eq:bdry-cond-alpha-beta-rep}. When the two
  conditions
  \begin{equation}
    \label{eq:p-q}
    \Im(q) > 0\qquad \text{and}\qquad
    p = -\Re(q)
  \end{equation}
  are satisfied, the homogeneous system (i.e.: $g = 0$) has a
  nontrivial solution in $L^2(\R_+, \C^2)$ and the corresponding space
  of homogeneous solutions is complex one-dimensional.
  
  When \eqref {eq:p-q} is not satisfied, there are no nontrivial
  solutions to the homogeneous system.
\end{lemma}

\begin{proof}
  Let \eqref {eq:p-q} be satisfied.  The desired solutions are given
  by $\alpha(r) := \beta(r) := e^{\nu r}$ with $\nu := i (p + s + q)$.
  Because of $\Im(q) > 0$, these functions are of class
  $L^2(\R_+)$. The exponent $\nu$ is chosen such that $\alpha$
  satisfies the first equation (for $g = 0$). The second relation in
  \eqref {eq:p-q} implies $2 p = -q -\bar q$, and hence
  $(p + s + q) = (-p + s - \bar q)$. This yields
  \begin{align*}
    \beta'(r) = \nu\, e^{\nu r}
    = i\, (p + s + q)\, e^{\nu r}
    = i\, (- p + s - \bar q)\, e^{\nu r}\,,
  \end{align*}
  hence the $\beta$-equation is also satisfied.

  \smallskip The system matrix of \eqref {eq:ode-alpha-hom}--\eqref
  {eq:ode-beta-hom} has the eigenvalues $i s\pm i \sqrt{p^2 - |q|^2}$.
  When \eqref {eq:p-q} is satisfied, the eigenvalues are
  $i s\mp \Im(q)$. There is one decaying and one growing
  solution. This shows that the solution space is at most complex
  one-dimensional.
  
  \smallskip Let us study the situation that \eqref {eq:p-q} is not
  satisfied.  In the case $p^2 < |q|^2$, there are two distinct
  eigenvalues, hence all solutions have the form of exponentials and
  only one of them is decaying. With this knowledge, the above
  calculations provide that the two conditions of \eqref {eq:p-q} are
  necessary.
  
  In the case $p^2 \ge |q|^2$, there are no eigenvalues with
  non-vanishing real part, hence there are no decaying solutions.
\end{proof}

In the half-space application [S1], we demand for $\mA$ the odd
symmetry $\mA\circ Q = -Q \mA$.  By Lemma~\ref {lem:prop-A-odd}, there
holds $a_0 := (A_{1,1} + A_{2,2})/2 = 0$ and $A_{1,2}$ is purely
imaginary. The coefficients $p$ and $q$ are therefore
\begin{equation}
  \label {eq:hom-pq-rep2}
  p = \mu/\rho\, -\, t g_0\,,\qquad
  q = - t\,g_* + i\, \Im(A_{1,2})/\rho\,.
\end{equation}
This leads to the following result about critical parameters.

\begin{corollary}[Critical parameters of $\mP_\eps$ for edges]
  \label{cor:red-dyn-result-m-edge}
  Let the setting be that of Subsection \ref {ssec.2Dhex} with domain
  $\Omega_+$ and a perturbation $\mA$ with the odd symmetry
  $(Q \mA)\circ Q = - \mA$.  We consider $\mP_\eps$ with
  Floquet-parameter $\tau = t\, \kappa_2$ with $t\in \R$. We study
  $\xi = \xi_3^+$ and use the basis functions with
  $\Phi_2 = \Phi_1\circ Q$.  The reduced spatial dynamics \eqref
  {eq:ode-alpha-hom}--\eqref {eq:ode-beta-hom} with the boundary
  condition \eqref {eq:bdry-cond-alpha-beta-rep} possess a nontrivial
  homogeneous solution if, and only if,
  \begin{equation}
    \label{eq:cond-nontr-kernel-edge}
    \Im(A_{1,2}) > 0\qquad\text{and}\qquad
    \mu = t\, (g_0 + g_*)\, \rho\,.
  \end{equation}
  When \eqref {eq:cond-nontr-kernel-edge} is satisfied, the solution
  space is complex one-dimensional.
\end{corollary}

\begin{proof} 
  The condition $p = -\Re(q)$ of \eqref {eq:p-q}, with $p$ and $q$
  from \eqref {eq:hom-pq-rep2} yields $\mu/\rho\, - t g_0 = t\,g_*$.
  This provides the second condition in \eqref
  {eq:cond-nontr-kernel-edge}. The condition on the imaginary part of
  $A_{1,2}$ follows from $\Im(q) = \Im(A_{1,2})/\rho$.
\end{proof}

We note that \eqref {eq:cond-nontr-kernel-edge} provides the claim on
the index in \eqref {eq:index-curve}.

\subsection{Setting [S2]: Interface separating different periodic
  media}

In this subsection we treat the problem corresponding to the whole
space problem $\DD = \R^2$ with different perturbations in the two
halfspaces $\DD_\pm$.

When $\mA$ has an even symmetry, there holds $A_{1,1} = A_{2,2}$ such
that the parameter $s$ is independent of the perturbation (as it turns
out, $s$ will not be relevant in the following). Another consequence
of an even symmetry of $\mA$ is that $A_{1,2}$ is real, hence $q$ is
real.

As we model an interface, we now consider $r\in \R$ and have the
parameters $(p, q) = (p_+, q_+)$ for $r>0$ and $(p, q) = (p_-, q_-)$
for $r<0$.  Using $a_0 = (A_{1,1} + A_{2,2})/2$ of the right medium,
the coefficients are
\begin{align}
  \label {eq:hom-p-rep}
  p_\pm &= \left[ \mu  \pm a_0\right]/\rho - t g_0\,,\\
  \label {eq:hom-q-rep}
  q_\pm &= - t\,g_* \pm A_{1,2}/\rho\,.
\end{align}

\begin{lemma}[Conditions for a nontrivial kernel for interfaces]
  \label {lem:nontriv-kernel}
  Let the homogeneous system for two media be given by \eqref
  {eq:ode-alpha-hom}--\eqref {eq:ode-beta-hom} with
  $(p,q) = (p_+,q_+)$ for $r>0$ and $(p,q) = (p_-,q_-)$ for $r<0$.
  Let the coefficient $q$ be real and let $q_+$ and $q_-$ have
  opposite signs. The system has a nontrivial solution
  $(\alpha,\beta) \not\equiv 0$ of class $L^2(\R)$ if the parameters
  satisfy
  \begin{equation}
    \label{eq:p+q-}
    p_+\, q_- =  p_-\, q_+\,,
  \end{equation}
  and there holds $|p_\pm| < |q_\pm|$.  For critical parameters, the
  space of homogeneous solutions is complex one-dimensional.
\end{lemma}
  
\begin{proof}
  The ansatz for a nontrivial solution for $\pm r>0$ is
  \begin{align*}
    \alpha(r) = e^{\nu_\pm r}\,, \quad 
    \beta(r) = B\, e^{\nu_\pm r}\,.
  \end{align*}
  In order to have decaying solutions, we have to make sure that
  $\Re(\nu_+) < 0$ and $\Re(\nu_-) > 0$ are satisfied.  Equations
  \eqref {eq:ode-alpha-hom}--\eqref {eq:ode-beta-hom} are satisfied
  when
  \begin{align*}
    \nu_\pm = i p_\pm + i s_\pm + i q_\pm B\,,\qquad
    \nu_\pm B = -i p_\pm B + i s_\pm B - i \bar q_\pm\,.
  \end{align*}
  After a multiplication of the first equation with $B$, the terms
  containing $\nu_\pm$ and those containing $s_\pm$ are the same in
  both equations. Equating the resulting right-hand sides and dividing
  by $i$ provides
  \begin{equation}
    \label{eq:28354}
    2 p_\pm B = - (B^2 q_\pm + \bar q_\pm)\,.
  \end{equation}
  The solutions $B_{1,2}$ of this quadratic equation are
  \begin{align*}
    B_1 = - \frac{p_\pm}{q_\pm} + \sqrt{(p_\pm/q_\pm)^2 - 1}\,,\\
    B_2 = - \frac{p_\pm}{q_\pm} - \sqrt{(p_\pm/q_\pm)^2 - 1}\,.
  \end{align*}
  We find a solution with non-vanishing imaginary part when
  $|p_\pm| < |q_\pm|$. Under this condition, we can satisfy
  $\Re(\nu_+) < 0$ and $\Re(\nu_-) > 0$ by choosing the solution $B$
  with the appropriate sign of the imaginary part.

  In order to have a solution that is continuous on $\R$, we want to
  have the same solution $B$ for $+$ and $-$. This is the case when
  $p_+/q_+ = p_-/q_-$ holds or, equivalently, when \eqref {eq:p+q-} is
  satisfied.
\end{proof}

\begin{corollary}[Critical parameters of $\mP_\eps$ for interfaces]
  \label{cor:red-dyn-result-m-inter}
  We consider the setting of Subsection \ref {ssec.2Dhex} with domain
  $\Omega_\infty$, let the perturbation $\mA_+$ have the even symmetry
  $\mA_+\circ Q = Q\mA_+$, and let $\mA$ be $\pm \mA_+$ in
  $\Omega_\pm$. The matrix $A$ is calculated from \eqref
  {eq:matrices-eff-last} for $\mA_+$. We consider the operator
  $\mP_\eps$ with Floquet-parameter $\tau = t\, \kappa_2$ with
  $t\in \R$.  The system \eqref {eq:ode-alpha-hom}--\eqref
  {eq:ode-beta-hom} of reduced dynamics is non-invertible when
  $| a_0 | < | A_{1,2}|$ and
  \begin{equation}
    \label{eq:non-invertible-red-dyn}
    \mu = t\, (g_0  - g_*\, a_0/A_{1,2})\, \rho\,.
  \end{equation}
\end{corollary}

\begin{proof}
  The condition \eqref {eq:p+q-} with the parameters of \eqref
  {eq:hom-p-rep} and \eqref {eq:hom-q-rep} reads
  \begin{align*}
    &\left( \mu + a_0 - t g_0 \rho\right)
      \left( - t\rho g_* - A_{1,2}\right)
      =
      \left( \mu - a_0 - t g_0 \rho\right)
      \left( - t\rho g_* +  A_{1,2}\right)\,.
  \end{align*}
  Expanding both sides, three terms on the left coincide with three
  terms on the right.  The condition simplifies to
  $(\mu - t g_0 \rho)\, A_{1,2} = - a_0\, t\rho g_*$ or, equivalently,
  to \eqref {eq:non-invertible-red-dyn}.

  For the critical parameters, there holds
  $p_\pm = (a_0/A_{1,2}) q_\pm$. The condition $|p_\pm| < |q_\pm|$
  hence transforms into $| a_0 | < | A_{1,2}|$. Furthermore,
  $q_+q_- = t^2 g_*^2 - A_{1,2}^2/\rho^2$, so that $q_+q_- < 0$ is
  equivalent to $|t\rho g_*| < |A_{1,2}|$.  For $t = 0$ the three
  conditions of \eqref {eq:p+q-} reduce to $\mu = 0$ and
  $|a_0| < |A_{1,2}|$, by continuity they hold for small $|t|$ and
  $|\mu|$.
\end{proof}

Formula \eqref {eq:non-invertible-red-dyn} for $\mu$ provides the
index statement \eqref {eq:index-curve-mP-Omega}.  We note that, when
$| a_0| < | A_{1,2}|$ holds, the last condition of Corollary \ref
{cor:red-dyn-result-m-inter} is satisfied when $|\mu|$ and $t$ are
sufficiently small.

\subsection{Non-existence of solutions to the effective system}

\begin{lemma}[Non-existence for critical parameters]
  \label {lem:crit-p}
  Let the situation be that of Lemma \ref {lem:nontriv-kernel-edge} or
  that of Lemma \ref {lem:nontriv-kernel}. We assume that $p$, $s$,
  $q$ are critical parameters, there exists a nontrivial homogeneous
  solution $(\alpha_0, \beta_0)$.  Let the right-hand side
  $g:\R\to \R$ be such that $\int g(r) \bar\alpha_0(r)\, dr \neq 0$.
  Then, there are no $L^2$-solutions to the inhomogeneous system
  \eqref {eq:ode-alpha-hom}--\eqref {eq:ode-beta-hom}.
\end{lemma}

\begin{proof} We perform the proof for the case $I = (0,\infty)$. We
  fix a nontrivial function $g : I \to \R$ with the integral
  property. For a contradiction argument, we assume that
  $(\alpha, \beta)$ is a solution to the inhomogeneous system.  We use
  the solution to the homogeneous system, given with
  $\nu := i (p + s + q)$ by $\alpha_0(r) := \beta_0(r) := e^{\nu
    r}$. We multiply the equation for $\alpha$ with $\bar\alpha_0$ and
  the equation for $\beta$ with $\bar\beta_0$ and {\em subtract} the
  two results. We obtain
  \begin{equation}\label{eq:diverging-1}
    \bar\alpha_0\, \alpha'
    - \bar\beta_0\, \beta'
    = \bar\alpha_0\, (i p \alpha + i s \alpha + i q \beta + i A_0 g)
    - \bar\beta_0\, (- i p \beta + i s \beta - i \bar q \alpha)\,.
  \end{equation}
  Similarly, we take the complex conjugate of the equations for
  $\alpha_0$ and $\beta_0$, and multiply with $\alpha$ and $\beta$,
  respectively. Subtracting the two results, we obtain
  \begin{equation}\label{eq:diverging-2}
    \bar\alpha_0'\, \alpha
    - \bar\beta_0'\, \beta
    = (-i p \bar\alpha_0 - i s \bar\alpha_0 - i \bar q \bar\beta_0)\, \alpha
    - (i p \bar\beta_0 - i s \bar\beta_0 + i q \bar\alpha_0)\, \beta\,.
  \end{equation}
  The right-hand sides of \eqref{eq:diverging-1} and
  \eqref{eq:diverging-2} are identical up to their signs and the term
  $\bar\alpha_0\, i A_0 g$.  Adding the two equations therefore yields
  \begin{equation*}
    \bar\alpha_0\, \alpha'
    - \bar\beta_0\, \beta'
    + \bar\alpha_0'\, \alpha
    - \bar\beta_0'\, \beta
    = i \bar\alpha_0\, A_0 g\,.
  \end{equation*}
  On the left, we recognize the derivative
  $(\bar\alpha_0\, \alpha - \bar\beta_0\, \beta)'$. Integrating over
  $(0,\infty)$, exploiting exponential decay for $r\to\infty$, we
  therefore obtain
  \begin{align*}
    -(\bar\alpha_0\, \alpha - \bar\beta_0\, \beta)(0)
    = \int_0^\infty  (\bar\alpha_0\, \alpha - \bar\beta_0\, \beta)'
    = i \int_0^\infty\bar\alpha_0\, A_0 g \neq 0\,.
  \end{align*}
  Using $\bar\alpha_0(0) = \bar\beta_0(0)$ and $\alpha(0) = \beta(0)$,
  we see that the left-hand side vanishes. This provides the desired
  contradiction.

  \smallskip The proof for the case $I = (-\infty,\infty)$ follows the
  same lines.
\end{proof}

\section{Numerical experiments}
\label{sec.numerics}

We use the hexagonal structure outlined in Subsection \ref
{ssec.2Dhex} and the lattice $\Z v_1 + \Z v_2$.  In the triangle
$(0,v_1,v_2)$, the potential $\mV$ is chosen as follows: For the
center-point $c = (v_1 + v_2)/3$, we set $\mV(x) = 0$ when
$|x-c|\ge 0.2$ and $\mV(x) = -20$ when $|x-c|\le 0.1$, with a linear
slope in the radial direction in between these two regions. This
potential is reflected by $Q$ to the triangle $(0,v_2,v_2-v_1)$ and
then extended periodically.  The field $\mA$ is chosen in a similar
way, the vector $\mA(x)$ points always in direction $v_2$, its length
is $0$ when $|x-c|\ge 0.25$ and $\mA(x) = (1,\sqrt{3})$ when
$|x-c|\le 0.125$, with a linear transition in the radial variable.

Calculations on the parallelogram with quasiperiodicity conditions
yield the $2\times 2$ matrices that enter in the reduced spatial
dynamics. In a fine resolution of the domain with $243602$ elements,
we obtain for the two Dirac points $(k_1, k_2)$ with $k_2 = 0$ the
following results: $k_1 = -4.1888$, $\lambda_0 = 12.2359$,
$\rho = 4.7809$, $\rho g_0 = -0.0085$, $\rho g_* = 4.1235$,
$\Im(A_{1,2}) = 3.068$.  For $W$, the entry is
$\Im(\cA_{1,2}) = 1.8334$.  For the other Dirac point, we find
$k_1 = 4.1888$, $\lambda_0 = 12.2359$, $\rho = 4.7829$,
$\rho g_0 = 0.0085$, $\rho g_* = -4.1235$, $\Im(A_{1,2}) = -3.068$.
For $W$, the entry is $\Im(\cA_{1,2}) = 1.8334$.

Accordingly, the predictions of our theory, as summarized in Theorem
\ref {thm:main}, are the following: For the perturbation $\mA$, a
curve of eigenvalues in the spectral gap exists in
$\xi^- = -4\pi/3\, e_1$ and no such curve exists in $\xi^+ =
-\xi^-$. This can be read off from the signs of $\Im(A_{1,2})$. The
quantity $g_0 + g_*$ is positive in $\xi^-$ and negative in
$\xi^+$. Accordingly, the curve of edge eigenvalues near $\xi^-$ moves
upwards when $t$ is increasing.

For the perturbation $\cW$, curves of eigenvalues exist in both Dirac
points as $\Im(\cA_{1,2})$ is positive in both points. In $\xi^+$, the
curve is moving downward, in $\xi^-$, the curve is moving upward.

\begin{figure}[ht]\centering
  \includegraphics[width=0.53\textwidth,height=34mm]{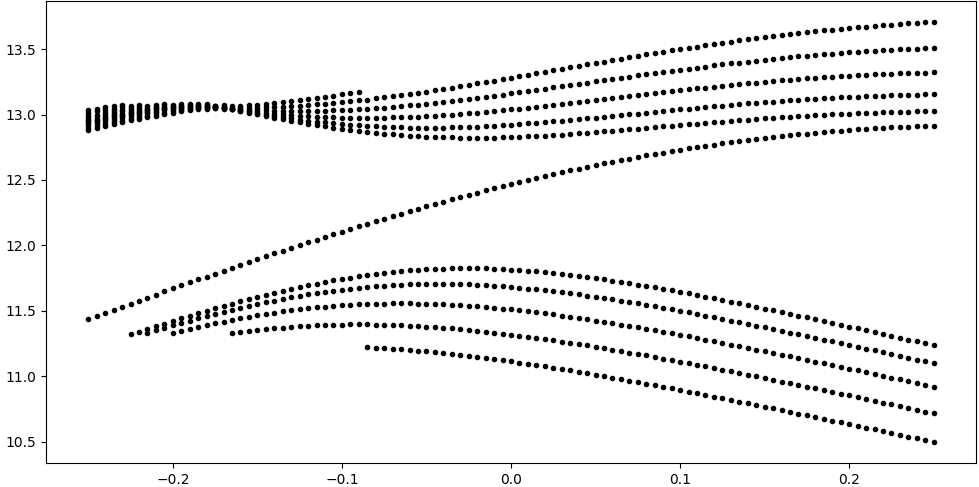}\hfill
  \begin{minipage}[b]{0.45\linewidth}
    \includegraphics[width=0.99\textwidth,height=18mm]{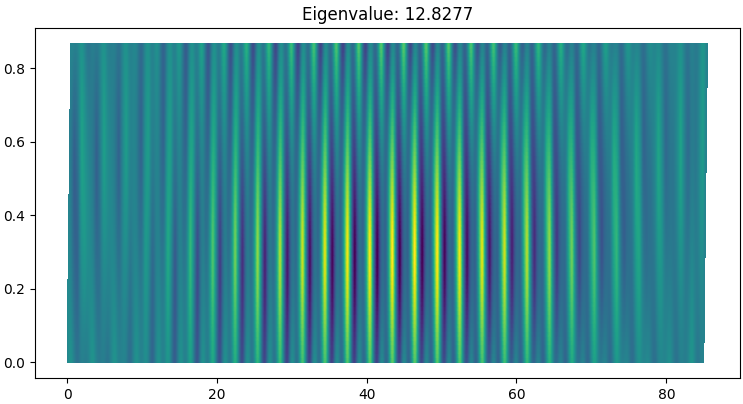}
    \includegraphics[width=0.99\textwidth,height=18mm]{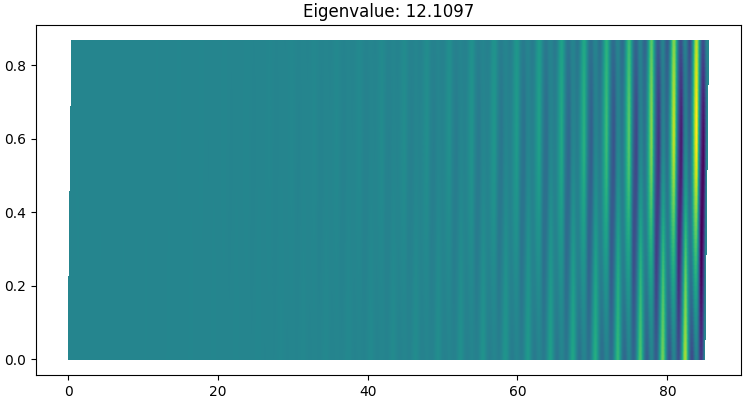}
  \end{minipage}
  \caption{The problem on $(0,85)\, v_1 \oplus (0,1)\, v_2$ for
    $\eps = 0.15$. Left: Plotted are $11$ of the $12$ eigenvalues of
    the problem that are closest to the value $12.2$.  The horizontal
    axis is $k_2$, it runs from $-0.25$ to $0.25$, we perturb $\xi$ by
    $k_2 e_2$. The vertical axis shows the numerical eigenvalue, the
    axis runs from $10.5$ to $13.5$. We clearly see the curve of
    eigenvalues that moves upward, the corresponding eigenfunctions
    are edge-modes of the left boundary. Right, top: The eigenfunction
    for the eigenvalue $12.83$, a classical bulk mode. Right, bottom:
    The exceptional eigenfunction for the eigenvalue $12.11$, it is an
    edge mode for the Dirichlet boundary. The eigenfunctions are both
    for $t = 0$.}
  \label{fig:strip}
\end{figure}

\smallskip In order to check these predictions, we calculated
eigenvalues in strips that consist of $85$ periodicity parallelograms
and $75$ points in horizontal direction in each periodicity cell. This
leads to $930920$ elements to discretize the domain. We imposed
quasiperiodicity conditions on top and bottom with the
quasiperiodicity moment $-\xi + \eps t \kappa_2$.  On the left
boundary, we impose a homogeneous Neumann condition, on the right
boundary, a homogeneous Dirichlet condition.  The eigenfunction
corresponding to the edge mode for $t = 0$ is plotted in Figure \ref
{fig:edge-mode}, other findings are in Figure \ref {fig:strip}.

We have to include one further comment on Figure \ref {fig:strip}. We
let the numerics solve for $12$ eigenvalues on the strip, but we plot
only $11$ of them in the left part of Figure \ref {fig:strip}. We
detect the mode that corresponds to an edge mode on the right boundary
by checking if more than $40\%$ of the $L^2$-squared norm of the
eigenfunction is in the last $25\%$ of the domain. These eigenvalues
are deleted from the list. This deletes a curve that is moving
downward.

Let us discuss the slope of the upward moving curve, which is about
$4$ in the numerical results. Our prediction was
$\mu = t\, (g_0 + g_*)\, \rho$ in \eqref {eq:cond-nontr-kernel-edge}.
The variable $t$ is used in the variation of the quasiperiodicity,
$\eps \tau = \eps t \kappa_2$, which has to be compared with $k_2 e_2$
of the numerics. There is a pre-factor of
$\eps\, 2/\sqrt{3} \approx 1.15\,\eps$ between the two. On the other
hand: In the numerical results, we plot eigenvalues which are
described as $\lambda = \lambda_0 + \eps\mu$. We therefore have to
compare the numerical slope of about $4$ with the analytical slope of
$(g_0 + g_*)\, \rho/ 1.15$. We observe a good agreement.

\begin{figure}[ht]\centering
  \includegraphics[width=0.55\textwidth,height=34mm]{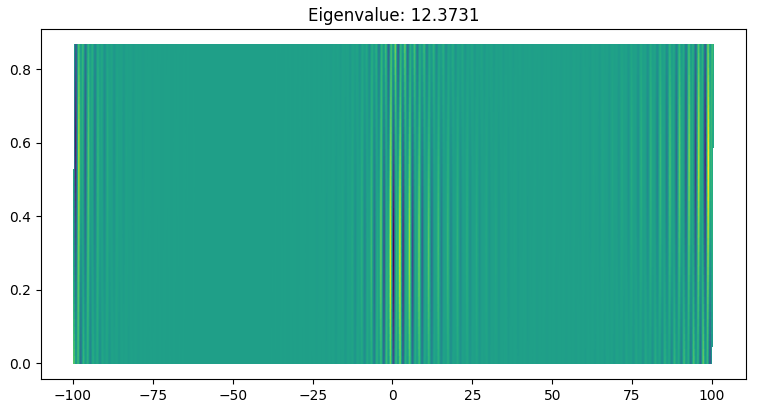}\hfill
  \begin{minipage}[b]{0.44\linewidth}
    \includegraphics[width=0.99\textwidth,height=18mm]{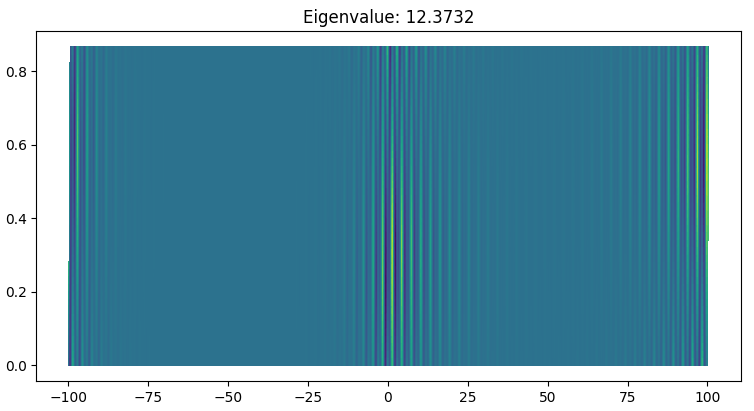}
    \includegraphics[width=0.99\textwidth,height=18mm]{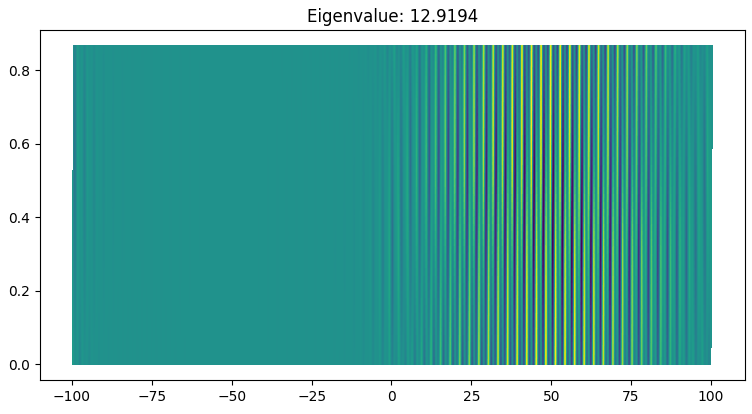}
  \end{minipage}
  \caption{The problem on the large domain
    $(-100, 100)\, v_1 \oplus (0,1)\, v_2$ for the operator $\cP_\eps$
    with $\eps = 0.5$ for an even perturbation $\cW$ with an interface
    along $\Sigma$. Left: We see the interface mode, located near
    $\Sigma$. The calculations are made with periodicity conditions
    that identify $-100\, v_1 \oplus \Sigma$ with
    $100\, v_1 \oplus \Sigma$. The function $\cW$ is constructed as
    follows: Within each periodicity cell, four centers are defined by
    the centers of the two triangles plus or minus the vector
    $0.04\cdot (\sqrt{3},-1)$, in balls of the radius $2/30$ around
    these four centers, the absolute value of $\cW$ has the maximum
    $80.0$ and is otherwise constructed as a Lipschitz function with
    linear decay in the radius to zero just as $\mV$. The sign is
    different in the two points near one center and it is chosen such
    that $\cW$ is $Q$-symmetric.  Right, top: As we imposed
    periodicity conditions, there is a second eigenfunction that is
    located at the interface at $\Sigma$ and at the periodic
    boundary. Right, bottom: One of the other eigenfunctions; these
    are supported mainly in one or the other subdomain. }
  \label{fig:strip-interface}
\end{figure}

We could also confirm numerically that there is no edge-mode in the
spectral gap near the Dirac point $\xi$. Furthermore, the qualitative
behavior regarding the perturbation $\cW$ could also be verified. Also
in experiments with interfaces that separate two media, we could
verify the theoretical predictions, compare Figure \ref
{fig:strip-interface}.

\section{Verification of the spectral properties}
\label{sec.verification}

We turn to the proof of our main result, Theorem \ref {thm:main}. We
are given a non-degenerate Dirac point $(\xi,\lambda_0)$ with
two-dimensional eigenspace, spanned by $\Phi_1$ and $\Phi_2$, the
coefficients $\mV$ and $\mA$ are periodic and, additionally, $\mV$ is
even and $\mA$ is odd.  A parameter $\eta_0>0$ describes the width of
the spectral gap.  Matrices $F$, $M$, $G$ and $A$ of \eqref
{eq:matrices-eff}--\eqref {eq:matrices-eff-last} describe the reduced
spatial dynamics and provide the numbers $\rho>0$ and
$g_0, g_*\in \R$. For every $t\in \R$ we set
\begin{equation}
  \label{eq:mu-t}
  \mu_t = t\, (g_0 + g_*)\, \rho \in \R\,.
\end{equation}
Corollary \ref {cor:red-dyn-result-m-edge} provides that $\mu_t$ of
\eqref {eq:mu-t} is the critical parameter in the reduced spatial
dynamics \eqref {eq:alpha-beta}.

\subsection{Bounded domains, eigenfunctions, and their limits}

In this subsection, we consider bounded domains. For a parameter
$R\in \N$, we study the domain $(0,R)\, v_1\oplus \Sigma$ and the
properties of the operator $\mP_\eps$ on this domain. The precise
description is obtained by restricting the original equation \eqref
{eq:mP-spectral-tau} to this bounded domain.  The problem encodes
Neumann boundary conditions along $\Sigma$ and $R\,v_1 + \Sigma$,
quasiperiodicity conditions along the lateral boundaries, using a
parameter $t\in \R$ to encode the perturbation $\tau = t\, \kappa_2$
in the vertical quasiperiodicity.

\begin{lemma}[Limits of eigenfunctions on bounded domains]
  \label{lem:limits-ev-bdd}
  We consider the situation of Theorem \ref {thm:main} and fix
  $\eps>0$.  For two sequences $\N\ni R_j\to \infty$ and $t_j\to t$,
  we study $L^2$-normalized functions $u_j$ of $\mP_{\eps}$ on the
  domains $\Omega_j := (0,R_j)\, v_1\oplus \Sigma$ with the
  quasiperiodicity prescribed by $t_j$. We assume that the
  corresponding functions
  $\phi_j = u_j\, e^{i\xi\cdot x + i\eps \tau_j\cdot x}$ are
  eigenfunctions of $\mP_{\eps}$ with eigenvalues
  $\lambda_j = \lambda_0 + \eps \mu_j \in [\lambda_0 - 3\eps\eta_0/4,
  \lambda_0 + 3\eps\eta_0/4]$ in the spectral gap.  Then, there holds:

  \medskip {\em (1) Limit function for large domains.} There exists a
  subsequence $j\to \infty$ and a limit function $u : \Omega\to \C$ on
  the limit domain $\Omega = (0,\infty)\, v_1\oplus \Sigma$ such that
  the following holds (along the subsequence): $u\in L^2(\Omega)$ and
  $\|u\|_{L^2} \le 1$. The convergence $u_j\to u$ holds pointwise
  almost everywhere and it is, on every bounded subdomain of $\Omega$,
  a strong convergence in $L^2$. There holds
  $\lambda_j\to \lambda_*\in [\lambda_0 - 3\eps\eta_0/4, \lambda_0 +
  3\eps\eta_0/4]$. The limit function $u$ provides a solution
  $\phi = u\, e^{i\xi\cdot x + i\eps \tau\cdot x}$ of
  $\mP_\eps \phi = \lambda_* \phi$ on $\Omega$.

  \medskip {\em (2) Energy near boundaries.} For $u_j\to u$ as in Item
  (1) there holds
  \begin{equation}
    \label{eq:L2-mass-boundaries}
    \int_{\Omega\cap \{ \kappa_1\cdot x < 2\}} |u_j|^2 
    + \int_{\Omega\cap \{ \kappa_1\cdot x > R_j - 2\}} |u_j|^2 \not\to 0\,.
  \end{equation}
\end{lemma}

\begin{proof}
  (1) By choosing a subsequence, we find a limit function
  $u \in L^2(\Omega)$ such that the sequence $u_j$ converges weakly to
  $u$.  This yields the limit $u$ and, by weak lower semi-continuity
  of the norm, $\|u\|_{L^2} \le 1$. For arbitrary $L>0$, on the
  bounded subset $(0,L)\, v_1\oplus \Sigma$, we can use Caccioppoli
  estimates to conclude the boundedness of the sequence $u_j$ in
  $H^1((0,L)\, v_1\oplus \Sigma)$. This implies that the convergence
  $u_j\to u$ is, locally, a weak $H^1$ and a strong $L^2$ convergence.
  As a limit of solutions, $u$ provides a solution of the eigenvalue
  problem with eigenvalue $\lambda_*$.

  We note that we do not obtain $u\neq 0$; because of this lack of
  information, $u$ is not necessarily an eigenfunction.

  (2) In order to obtain \eqref {eq:L2-mass-boundaries}, we must
  exploit the spectral gap property. We work with a contradiction
  argument and assume that convergence to zero holds in \eqref
  {eq:L2-mass-boundaries}.  As in Item (1), we can use Caccioppoli
  estimates to conclude that the $H^1$-norms of
  $u_j|_{\Omega\cap \{ \kappa_1\cdot x < 1\}}$ and
  $u_j|_{\Omega\cap \{ \kappa_1\cdot x > R_j - 1\}}$ tend to zero.

  We can now introduce truncations of $u_j$. We choose a smooth (left)
  cut-off function $\theta_\ell: \Omega \to [0,1]$ that vanishes along
  $\Sigma$ such that the support of $1 - \theta_\ell$ is contained in
  $\Omega\cap \{ \kappa_1\cdot x < 1\}$. Similarly, we choose a smooth (right)
  cut-off function
  $\theta_r: (-\infty,0)\, v_1\oplus\Sigma = \Omega_- \to [0,1]$ that
  vanishes along $\Sigma$ such that the support of $1 - \theta_r$ is
  contained in $\Omega_-\cap \{ \kappa_1\cdot x > -1\}$. A sequence of cut-off
  functions for the domains $\Omega_j$ is then given by
  \begin{equation*}
    \vth_j : \Omega_j\to [0,1]\,,
    x \mapsto \theta_\ell(x)\cdot \theta_r(x - R_j v_1)\,.
  \end{equation*}
  
  The functions $v_j := \vth_j\, u_j$ (or, more precisely, their
  trivial extensions) are elements of $H^1(\Omega_\infty)$ on the
  domain $\Omega_\infty = (-\infty,\infty)\, v_1\oplus\Sigma$. They
  provide solutions
  $\psi_j = v_j\, e^{i\xi\cdot x + i\eps \tau_j\cdot x}$ to
  $\mP_\eps \psi_j - \lambda_j \psi_j = F_j$; the error functions
  $F_j$ appear from terms where derivatives act on $\vth_j$, all
  contributions contain either the factor $u_j$ or the factor
  $\nabla u_j$. Our assumption that \eqref {eq:L2-mass-boundaries}
  does not hold implies $F_j\to 0$ in $L^2(\Omega_\infty)$.

  The values $\lambda_j$ are all in the spectral gap for $\tau_j$.
  The uniform bound for the resolvent (we recall that $\eps$ is kept
  fixed) implies the strong $L^2(\Omega_\infty)$-convergence
  $v_j \to 0$. Outside the bounded regions near the boundaries, there
  holds $u_j = v_j$. We can therefore conclude $u_j \to 0$ in
  $L^2(\Omega_j)$. This is in contradiction to the fact that $u_j$ has
  norm $1$.
\end{proof}

Regarding the formulation of the subsequent lemma, we use the
following conventions. Given $t\in \R$, we use the corresponding
$\mu = \mu_t\in \R$ of \eqref {eq:mu-t}. Given $t$ and $\mu$, the
matrices $F$, $G$, and $A$ of the Dirac point define $p, q, s$ of the
reduced spatial dynamics. When we choose a function $g$ ``as in Lemma
\ref {lem:crit-p}'', we refer to the condition of a non-vanishing
integral of $g$ against the homogeneous solution $\alpha_0$. As we
choose $g$ with compact support, the integral in \eqref {eq:ev-g-prod}
is well-defined for small $\eps_j$.

\begin{lemma}[Eigenfunctions on bounded domains]
  \label{lem:ev-bdd-2}
  We consider the situation of Theorem \ref {thm:main} and a sequence
  $0 < \eps_j\to 0$.  We choose $t_+>0$ (smaller than
  $t_1/|\kappa_1|$) with
  $|\mu_{t_+}| = t_+\,\rho\, |g_0 + g_*| \le \eta_0/2$ and set
  $t_- = -t_+ < 0$.  The following properties hold.
  
  \smallskip {\em (1) At most two eigenfunctions.} For parameters
  $\eps = \eps_j$, $R$ and $t$, let $X$ be the space spanned by all
  eigenfunctions of $\mP_\eps$ on the bounded domain with parameter
  $t$ with eigenvalues in
  $[\lambda_0 - 3\eps\eta_0/4, \lambda_0 + 3\eps\eta_0/4]$. Then:
  \begin{equation*}
    \exists j_0\in \N\ \forall j\ge j_0\ \exists
    R_j^0\in \N\ \forall R\ge R^0_j\,,\forall t\in [t_-,t_+]:\qquad
    \dim(X) \le 2\,.
  \end{equation*}

  \smallskip {\em (2) Existence of an edge-mode.} We assume
  $\Im(A_{1,2}) > 0$ and use a function $g$ as in Lemma \ref
  {lem:crit-p}. Let $j_0$ and the sequence $(R_j^0)_j$ be as in
  (1). Then, for every sequence $t_j \to t$ and a possibly larger
  $j_0$, for every $R \ge R_j^0$, there holds $\dim(X) \ge 1$.  There
  exists a corresponding sequence of normalized eigenfunctions $u_j$
  with the property
  \begin{equation}
    \label{eq:ev-g-prod}
    \int_\Omega u_j(x)\, \sqrt{\eps_j}\, g(\eps_j\, \kappa_1\cdot x) \bar V_1(x)\, dx\
    \not\to\ 0\,.
  \end{equation}
  Furthermore, the corresponding eigenvalue $\lambda_j$ satisfies
  $(\lambda_j - \lambda_0)/\eps \to \mu_t$.
\end{lemma}

Regarding the scaling in \eqref {eq:ev-g-prod} we note that the
$L^2(\Omega)$-norm of
$x\mapsto \sqrt{\eps_j}\, g(\eps_j\, \kappa_1\cdot x) \bar V_1(x)$ is
of order $1$.

\begin{proof}
  (1) We work with a contradiction argument. Accordingly, we assume
  that there exists a subsequence $j\to \infty$ and sequences $R_j$
  with $\eps_j R_j\to \infty$ and $t_j\to t\in [t_-,t_+]$ such that
  $\dim(X_j) \ge 3$ when $X_j$ is spanned by eigenfunctions
  corresponding to $\eps_j$, $R_j$ and $t_j$. For every $j$, let three
  linearly independent orthonormal eigenfunctions be given by
  $u_j^{(1)}$, $u_j^{(2)}$ and $u_j^{(3)}$.

  We consider rescaled domains
  $\Omega_{\eps} := \Omega_{\eps_j} := (0,\eps_j R_j)\, v_1\oplus
  \eps_j\Sigma$. The normalized eigenfunctions are rescaled and,
  additionally, multiplied by $1/\sqrt{\eps_j}$. We set, for
  $m = 1,2,3$,
  \begin{equation}
    u^{\eps}_{(m)}(x) := \frac1{\sqrt{\eps_j}} u_j^{(m)}(x/\eps_j)\,.
  \end{equation}
  The sequence $u^{\eps}_{(m)} \in L^2(\Omega_\eps)$ satisfies
  \begin{equation}
    \label{eq:u-bound-eps}
    \eps^{-(d-1)} \| u^\eps_{(m)} \|^2_{L^2(\Omega_\eps)} = 1 \,.
  \end{equation}
  We note that \eqref {eq:u-bound-eps} implies the boundedness
  assumption \eqref {eq:bdd}, we can therefore apply Theorem \ref
  {thm:hom} with the sequences $\eps = \eps_j$,
  $\tau = t_j \tau_0 = t_j \kappa_2$ and
  $\lambda_\eps := \lambda_0 + \eps\mu_\eps$. We find, for
  $m = 1,2,3$, a two-scale limit
  $u_{0,m}(r, y) = \alpha_m(r) V_1(y) + \beta_m(r) V_2(y)$ for
  $r\in (0,\infty)$, where $(\alpha_m,\beta_m)$ satisfies \eqref
  {eq:ode-alpha-hom}--\eqref {eq:ode-beta-hom} with right-hand side
  $g = 0$ and the property $\alpha_m, \beta_m \in L^2(\R_+)$. The
  solution space of the homogeneous problem \eqref
  {eq:ode-alpha-hom}--\eqref {eq:ode-beta-hom} is at most
  one-dimensional, hence the three pairs $(\alpha_1, \beta_1)$,
  $(\alpha_2, \beta_2)$, and $(\alpha_3, \beta_3)$ span at most a
  one-dimensional space. By a transformation of the base functions we
  can achieve $(\alpha_2, \beta_2) = (\alpha_3, \beta_3) = 0$.
   
  Proposition \ref {prop:compactness-twoscale} provides that, for a
  subsequence, locally, the strong two-scale convergence of
  $u^\eps_{(m)}$ holds for $m = 1,2,3$. We therefore have locally
  strong two-scale convergence (on thin domains) to zero for
  $m \in \{2, 3\}$.  This implies, for every $L > 0$,
  \begin{equation}
    \label{eq:to0-left}
    \int_{(0, L/\eps)\, v_1\oplus\Sigma} \left| u_j^{(m)} \right|^2 \to 0
    \quad \text{ as } j\to\infty
    \quad \text{ for } m \in \{2, 3\}\,.
  \end{equation}

  The same arguments can be used on the right boundary. Upon a change
  of the basis in the indices $m = 2$ and $m = 3$, for a further
  subsequence, we obtain the following: On the domain
  $\Omega_- := (-\infty,0)\, v_1\oplus\Sigma$, the three sequences
  $u_j^{(m)}(\cdot - R_j\, v_1)$ converge locally and there holds, for
  every $L > 0$,
  \begin{equation}
    \label{eq:to0-right}
    \int_{(R_j - L/\eps, R_j)\, v_1\oplus\Sigma} \left| u_j^{(3)} \right|^2 \to 0
    \quad \text{ as } j\to\infty\,.
  \end{equation}
  
  The sequence $u_j^{(3)}$ provides a contradiction. We can argue as
  in the derivation of \eqref {eq:L2-mass-boundaries} using a sequence
  of cut-off functions $\vth_j$ corresponding to the transitional
  domains $(0, L/\eps)\, v_1\oplus\Sigma$ and
  $(R_j - L/\eps, R_j)\, v_1\oplus\Sigma$ with $\nabla\vth_j$
  uniformly bounded by $C\eps_j$.  The sequence $\vth_j u_j^{(3)}$ is
  an approximate solution sequence on the whole space
  $\Omega_\infty := (-\infty,\infty)\, v_1\oplus\Sigma$ with a
  right-hand side $F_j$ which is, by \eqref {eq:to0-left} and \eqref
  {eq:to0-right}, in norm small compared to $\eps_j$. By the spectral
  gap assumption, the distance of the eigenvalue $\lambda_j$ to the
  spectrum of $\mP_\eps^+$ is of order $\eps_j$. By the resolvent
  estimate, the solution sequence $\vth_j u_j^{(3)}$ is therefore in
  $L^2$ small compared to the quantity $\eps_j/\eps_j = 1$, hence it
  is converging to zero. This is in contradiction to the
  normalization.
  
  \medskip (2) We recall that the sequences $\eps_j\to 0$,
  $R_j\to \infty$ and $t_j\to t$ are fixed. We consider the
  eigenfunctions on $\Omega_j = (0, R_j)\, v_1\oplus \Sigma$ with
  eigenvalues in the spectral gap.  As they span an at most
  $2$-dimensional space, we assume that $u_j^{(1)}$ and $u_j^{(2)}$
  form a basis. When the dimension of the space is smaller than $2$,
  the subsequent proof works with fewer basis functions.

  The problem on $\Omega_j = (0, R_j)\, v_1\oplus \Sigma$ is
  self-adjoint with a compact resolvent. We denote the complete family
  of normalized eigenfunctions by $u_j^{(m)}$ with $m\in \N$, the
  eigenvalues are $\lambda_j^{(m)}$ (for every $m\ge 3$, the
  corresponding eigenvalue is not in the spectral gap). For an
  arbitrary sequence $\Lambda_j$ in the spectral gap with the property
  $\mu_j := (\Lambda_j - \lambda_0)/\eps_j \to \mu$, the solution $v_j$
  of the problem
  $(\mP_{\eps_j} - \Lambda_j) v_j = f_j := \eps_j
  g(\eps_j\kappa_1\cdot) V_1$ can be written as
  \begin{align*}
    v_j\,
    &=\, \sum_{m\in \N} 
      \frac{\la f_j , u_j^{(m)} \ra}{\lambda_j^{(m)} - \Lambda_j}\  u_j^{(m)}\,
      =\, \sum_{m\in \{1,2\}} 
      \frac{\eps_j \la g(\eps_j\kappa_1\cdot) V_1 , u_j^{(m)} \ra}
      {\lambda_j^{(m)} - \lambda_0 - \mu_j\eps_j}\
      u_j^{(m)}  \, +  \, \sum_{m \ge 3} 
      \frac{\la f_j , u_j^{(m)} \ra}{\lambda_j^{(m)} - \Lambda_j}\  u_j^{(m)}\,.
  \end{align*}

  We can now conclude \eqref {eq:ev-g-prod} with a contradiction
  argument. To this end, we assume that the convergence
  $\sqrt{\eps_j} \la g(\eps_j \kappa_1\cdot) V_1 , u_j^{(m)} \ra \to
  0$ holds for $m = 1$ and for $m = 2$ (or that there are no
  eigenfunctions in the spectral gap). The two eigenvalues
  $\lambda_j^{(1)}$ and $\lambda_j^{(2)}$ are both in the spectral
  gap, more precisely,
  $| \lambda_j^{(m)} - \lambda_0| \le \eta_0\eps_j/4$, hence the
  denominator in the finite sum is bounded by a multiple of
  $\eps_j$. On the other hand, possibly choosing another sequence
  $\Lambda_j$ and, hence, another sequence $\mu_j\to \mu$, we can
  achieve that the denominator converges to zero only slightly faster
  than $\eps$, more precisely,
  $| \Lambda_j - \lambda_j^{(m)} | \ge c_j \eps_j$ with $c_j\to 0$
  slowly. As the numerator is assumed to be small compared to
  $\sqrt{\eps_j}$, we can obtain
  \begin{equation}
    \label{eq:g-ujm-prod}
    \frac{\eps_j \la g(\eps_j\kappa_1\cdot) V_1 , u_j^{(m)} \ra}
    {\lambda_j^{(m)} - \lambda_0 - \mu_j\eps_j}
    \le C\, \eps_j^{-1/2}
  \end{equation}
  along the sequence $j\to \infty$ for $m = 1,2$.

  As the eigenfunctions are orthonormal, the infinite sum can be
  estimated by a projection,
  \begin{align*}
    \left\| \sum_{m \ge 3} 
    \frac{\la f_j , u_j^{(m)} \ra}{\lambda_j^{(m)} - \Lambda_j}\
    u_j^{(m)} \right\|_{L^2}^2
    &\le
    (\eta_0/4)^{-2} \left\| \sum_{m \ge 3} 
    \la g(\eps_j\kappa_1\cdot) V_1 , u_j^{(m)} \ra\  u_j^{(m)} \right\|_{L^2}^2\\
    &\le (\eta_0/4)^{-2} \left\| g(\eps_j\kappa_1\cdot) V_1 \right\|_{L^2}^2
    \le C\, \eps_j^{-1}\,.
  \end{align*}
  The result is a bound for the sequence $v_j$, namely
  $\| v_j \|^2_{L^2(\Omega_j)} \le C\eps_j^{-1}$; it implies that the
  corresponding rescaled sequence $v^\eps = v_j(\cdot/\eps_j)$ used in
  Theorem \ref {thm:hom} satisfies
  $\eps^{-(d-1)} \| v^\eps \|^2_{L^2(\Omega_\eps)} = \eps_j \| v_j
  \|^2_{L^2(\Omega)} \le C$. Theorem \ref {thm:hom} can be applied and
  the sequence $v^\eps$ induces (via its two-scale limit) a solution
  to the reduced spatial dynamics of \eqref {eq:alpha-beta}. The limit
  satisfies the reduced spatial dynamics with right-hand side $g$. As
  this system has no solution by the choice of $g$, we have found the
  desired contradiction.

  \medskip It remains to verify that
  $(\lambda_j^{(m)} - \lambda_0)/\eps \to \mu_t$ for $m = 1$ or
  $m = 2$. 
  Indeed, in the opposite case, the denominator in \eqref
  {eq:g-ujm-prod} is of order $\eps_j$ and the numerator is bounded by
  $C\sqrt{\eps_j}$. This provides inequality \eqref
  {eq:g-ujm-prod}. We find the same contradiction.
\end{proof}

\begin{proof}[Proof of the existence part of Theorem \ref {thm:main}]
  A diagonal sequence argument shows that Item (2) of Lemma \ref
  {lem:ev-bdd-2} provides also another statement: For every
  sufficiently small $\eps>0$, there exists $R_j\to \infty$ and a
  corresponding sequence of normalized eigenfunctions, $(u_j)_j$ with
  property \eqref {eq:ev-g-prod} for fixed $\eps_j = \eps$.

  We use such a sequence.  Item (1) of Lemma \ref {lem:limits-ev-bdd}
  provides that the limit function is an eigenfunction on the
  unbounded domain $\Omega$.  It is non-vanishing on $\Omega$ because
  of \eqref {eq:ev-g-prod} for fixed $\eps$. This provides the desired
  eigenfunction for prescribed $\eps$ and $t$.

  The convergence property $(\lambda_j - \lambda_0)/\eps \to \mu_t$ as
  $\eps\to 0$ was shown as part of Item (2) in Lemma \ref
  {lem:ev-bdd-2}.
\end{proof}

\subsection{Uniqueness and simplicity of eigenvalues}

The next step regards uniqueness and simplicity of the eigenvalue.

\begin{lemma}[Unique and simple eigenvalue]
  \label{lem:simplicity}
  We study the situation of Theorem \ref {thm:main}. In particular,
  the interval
  $\cJ^\eps = [\lambda_0 - \eps\eta_0, \lambda_0 + \eps\eta_0]$ is
  contained in the spectral gap of $\mP_\eps^+$ for every
  $\eps\in (0,\eps_0)$. By Item (2) of Lemma \ref {lem:ev-bdd-2}, for
  every $\eps\in (0 , \eps_0)$ and every $t\in [t_-, t_+]$, there is
  an eigenvalue $\gamma_\eps(t)\in \cJ^\eps$ for $\mP_\eps$.  Choosing
  possibly a smaller value of $\eps_0$, there holds, for every
  $\eps\in (0,\eps_0)$ and every $t\in [t_-, t_+]$: For the tangential
  quasimoment $\tau = t \kappa_2$, there is only one eigenvalue of
  $\mP_\eps$ in the interval $\cJ^\eps$.
\end{lemma}

\smallskip {\em Remark.}  The problem is self-adjoint, hence every
geometrically simple eigenvalue is also algebraically simple.

\smallskip The subsequent proof relies on the fact that the system of
reduced spatial dynamics has nontrivial solutions to the homogeneous
problem only for the critical value of $\mu$ and that the
corresponding kernel is one-dimensional.

\begin{proof}
  We assume that, for sequences $\eps = \eps_j \to 0$ and $t_j\to t$,
  on the original domain $\Omega = \R_+\, v_1 \oplus \Sigma$, there
  are two linearly independent eigenfunctions with eigenvalues in
  $\cJ^\eps$. We denote the eigenfunctions as $u^j_A$ and $u^j_B$ and
  the two eigenvalues as
  $\lambda^\eps_A = \lambda_0 + \eps \mu^\eps_A$ and
  $\lambda^\eps_B = \lambda_0 + \eps \mu^\eps_B$. We may assume
  $\mu^\eps_A \to \mu_A$ and $\mu^\eps_B \to \mu_B$. We use orthogonal
  functions $u^j_A$ and $u^j_B$ and normalize by
  $\| u^j_A \|^2_{L^2(\Omega)} = \| u^j_B \|^2_{L^2(\Omega)} =
  1/\eps$.
  
  We claim that we can choose $L > 0$ such that most of the $L^2$-norm
  of both $u^j_A$ and $u^j_B$ is in
  $\Omega_j = (0,L/\eps_j)\oplus \eps \Sigma$. Indeed, in the opposite
  case, with a cut-off function, we find approximate eigenfunctions to
  eigenvalues in the spectral gap for the whole-space problem.
  Additionally, using a cut-off argument, we can achieve that the
  eigenfunctions are approximate eigenfunctions with small right-hand
  sides $f^j_A$ and $f^j_B$, satisfying the Neumann condition at an
  artificial right boundary $R_j\, v_1\oplus \Sigma$.
  
  In the usual way, we rescale to obtain functions $u^\eps_A$ and
  $u^\eps_B$ on the thin domain
  $\Omega_\eps = (0,L)\, v_1 \oplus \eps\Sigma$. By choosing $L$
  large, we achieve
  $0.9 \le \eps^{-(d-1)} \| u^\eps_A \|^2_{L^2(\Omega_\eps)} \le 1$
  and
  $0.9 \le \eps^{-(d-1)} \| u^\eps_B \|^2_{L^2(\Omega_\eps)} \le 1$
  and the approximate orthogonality
  $\eps^{-(d-1)} \la u^\eps_A , u^\eps_B\ra_{L^2(\Omega_\eps)} \le
  0.1$.  The normalization allows to extract weakly two-scale
  convergent subsequences on thin domains with limits
  $u_A, u_B: (0,L)\times Y\to \C$. The homogenization result of Theorem
  \ref {thm:hom} determines their form,
  \begin{align*}
    u_A(r, y) = \alpha_A(r) V_1(y) + \beta_A(r) V_2(y)\,,\qquad
    u_B(r, y) = \alpha_B(r) V_1(y) + \beta_B(r) V_2(y)\,.
  \end{align*}
  The limit coefficients $(\alpha_A, \beta_A) : (0,L) \to \C^2$ and
  $(\alpha_B, \beta_B): (0,L) \to \C^2$ both satisfy the homogeneous
  reduced spatial dynamics, the first for $t$ and $\mu_A$, the second
  for $t$ and $\mu_B$.
  
  \smallskip By Proposition \ref {prop:compactness-twoscale}, the
  two-scale convergence of $u^\eps_A$ and $u^\eps_B$ is actually a
  local strong two-scale convergence. This implies that the limits
  $u_A$ and $u_B$ are nontrivial and not linearly dependent.

  \smallskip The limits are taken on $I = (0,\infty)$: for every
  $\delta>0$ we can choose $L$ such that at most a $\delta$-fraction
  of the mass of $u^j_A$ and $u^j_B$ lies outside of
  $(0,L/\eps_j)\, v_1\oplus\eps_j\Sigma$ (cut-off argument and
  resolvent bound), so the limit pairs are in $L^2(\R_+,\C^2)$ and
  satisfy the boundary condition of Theorem \ref {thm:hom}. By Lemma
  \ref {lem:nontriv-kernel-edge}, the reduced spatial dynamics has a
  nontrivial $L^2$-solution only for the critical value of $\mu$,
  hence $\mu_A = \mu_B = \mu$.  As the kernel for this value is
  one-dimensional, the solutions $(\alpha_A, \beta_A)$ and
  $(\alpha_B, \beta_B)$ are linearly dependent.  This is the desired
  contradiction.
\end{proof}

\begin{proof}[Conclusion of the proof of Theorem \ref {thm:main}]
  The existence of the eigenvalue was shown in Lemma \ref
  {lem:ev-bdd-2} and discussed above. Its uniqueness and simplicity
  was shown in Lemma \ref {lem:simplicity}.

  Theorem \ref {thm:main} makes also a statement for the case that the
  assumption $\Im(A_{1,2}) > 0$ is violated. For $\Im(A_{1,2}) \le 0$,
  we have to show that there are no eigenvalues in the spectral
  gap. This can be concluded as in the above proof of uniqueness of
  eigenvalues. Indeed, a sequence of eigenvalues in the gap would
  provide a solution to the homogeneous system of the reduced spatial
  dynamics. This provides a contradiction when $\Im(A_{1,2}) \le 0$
  holds.
  
  For simple eigenvalues, the curve $t \mapsto \gamma_\eps(t)$ is
  continuous by a general principle that relies only on the implicit
  function theorem, see \cite {Kato}.
\end{proof}

\section {Strong two-scale convergence}
\label{sec.strong-two-scale}

This section is devoted to the study of sequences of solutions.  We
write $u$ for periodic functions and $\phi$ for the corresponding
solutions of the problem $\mP_\eps^+ \phi = \lambda \phi$, always
assuming the relation $\phi(x) = u(x) e^{i(\xi + \eps\tau)\cdot x}$.

We consider truncated domains of the form
$\Omega = (0,R)\, v_1 \oplus \Sigma$. We write $\mP_\eps^+$ for the
elliptic operator in order to emphasize that we do not impose any
conditions on the boundaries $\Sigma$ and $Rv_1 + \Sigma$ (while the
quasiperiodicity conditions in direction $v_2$ are always imposed). We
first deal with local projections of eigenfunctions. The results are
then used to conclude the strong two-scale convergence of rescaled
eigenfunctions $u^\eps$ on domains $\Omega_\eps = \eps\Omega$ in the
limit $\eps\to 0$.

\subsubsection* {Local projections of eigenfunctions and comparison of
  norms}

Solutions $u$ on domains $\Omega = (0,R)\, v_1 \oplus \Sigma$ are
normalized with the norm
\begin{equation}
  \label{eq:u-boundedness}
  \| u \|_{sL} := \sup_{\N\ni z < R}  \| u \|_{L^2(z\, v_1 + Y)}\,.
\end{equation}
For a right hand side $f\in L^2(\Omega)$, we use the norm
\begin{equation}
  \label{eq:f-norm}
  \| f \|_F := \sum_{\N\ni z < R}  \| f \|_{L^2(z\, v_1 + Y)}\,.
\end{equation}

We apply Theorem 6.2 of \cite {Kirsch-Schweizer-radiation-2024} to the
operator $\mP_0^+$, which is a Helmholtz operator. The operator is
non-degenerate since the form $F$ is assumed to be non-degenerate
($\rho>0$), the full argument uses the quasiperiodic extension from
the end of the proof of Lemma \ref {lem:norm-comp}.  Theorem 6.2 of
\cite {Kirsch-Schweizer-radiation-2024} states that, for a given
spectral value $\lambda\in \R$, the space $Y_\mP$ of quasiperiodic
solutions on $\Omega$ coincides with the space $B_\mP$ of solutions
with a bounded $sL$-norm, the norm of \eqref {eq:u-boundedness},
$Y_\mP = B_\mP$. The interesting part of the statement is: Every
bounded solution is a quasiperiodic solution.

\smallskip In our proofs, we use shifts. Given a normalized solution
and $r\in\N$, the shifted version is
\begin{equation}
  \label{eq:shifted-u}
  \tilde U(x) := U(x+r\, v_1)\,,\quad
  \tilde U:(-r,R - r)\, v_1\oplus \Sigma\to \C\,.
\end{equation}
The shifted function solves the same equation as $U$ (on a shifted
domain) and the same normalization,
$\sup_{z\in \{-r, -r+1,...,R-r-1\}} \| \tilde U \|_{L^2(z\, v_1 + Y)}
= 1$.  Results on $\tilde U$ on a unit cell $Y$ provide results on $U$
on $r\, v_1 + Y$.

Part (1) of the subsequent Lemma \ref {lem:properties-appr-efcts} is a
variant of Lemma 2.7 in \cite {Schweizer-2023}. Loosely speaking, it
quantifies the local convergence of solutions $u$ to basis functions
$V_1$ and $V_2$ or, equivalently, of solutions $\phi$ to basis
functions $\Phi_\ell(x) = V_\ell(x) e^{i\xi \cdot x}$ of the limit
problem on the periodicity cell $Y$. To state the lemma in a clean
way, we introduce the projection
\begin{equation}
  \label{eq:projection}
  \Pi_X : L^2(Y)\to L^2(Y)\,,\quad u\mapsto \Pi_X(u) = c_1 V_1 + c_2 V_2\,,
\end{equation}
where $c_1, c_2\in \C$ are the coefficients such that
$\| u|_Y - c_1 V_1 - c_2 V_2 \|_{L^2(Y)}$ is minimized.  For functions
on a cell $r\, v_1 + Y$, the projections are defined accordingly.

\begin{lemma}[Properties of approximate eigenfunctions]
  \label{lem:properties-appr-efcts}
  We study domains $\Omega = (0,R)\, v_1 \oplus \Sigma$ and the
  elliptic operators $\mP_{\eps}^+$ depending on $\eps > 0$,
  $\lambda\in \R$, and $\tau \perp v_1$.  We consider normalized
  solutions $u\in H^1_\#(\Omega)$ with the property that
  $\phi(x) = u(x) e^{i(\xi + \eps\tau)\cdot x}$ satisfies
   \begin{equation}
    \label{eq:u-r-ass-1}
    \mP_{\eps}^+ \phi - \lambda \phi = f \text { on } \Omega \qquad
    \text{ with }\quad \| \phi \|_{sL} = \| u \|_{sL} = 1\,.
  \end{equation}
  The equation is demanded in the sense of distributions in $\Omega$
  such that no boundary conditions are imposed on $\Sigma$ or
  $R v_1 + \Sigma$. 

  \medskip (1) For an arbitrary error quantifier $\eta>0$, there exist
  $R_0, \mu_0, t_0, \eps_0,f_0 > 0$ with the following property: When
  the parameters of the problem satisfy $R > R_0$,
  $|\lambda - \lambda_0| < \mu_0$, $|\tau| < t_0$, $\eps < \eps_0$ and
  $\| f \|_F < f_0$, then, for every position $r\in \Z$ with
  $R_0 \le r \le R - R_0$, there holds
  \begin{equation}
    \label{eq:u-r-X-H1}
    \left\| u|_{r\, v_1 + Y} - \Pi_X( u |_{r\, v_1 + Y})
    \right\|_{H^1(r\, v_1 + Y)} \le \eta\,.
  \end{equation}

  \medskip (2) For an arbitrary error quantifier $\eta>0$ and
  arbitrary $\mu_1, t_1 >0$, there exist $R_0, \eps_0, f_0 > 0$ and
  $C_0>0$ with the following property: When the parameters of the
  problem satisfy $R > R_0$, $|\lambda - \lambda_0| < \mu_1 \eps$,
  $|\tau| < t_1$, $\eps < \eps_0$ and $\| f \|_F < f_0$, then, for
  arbitrary positions $z_-, z_+\in \Z$ with
  $R_0 \le z_- < z_+ < R - R_0$, the projections of solutions,
  \begin{align}
    \label{eq:zpm-conv+}
    \Pi_X(u |_{z_+\, v_1 + Y}) =: \alpha_{+} V_1 + \beta_{+} V_2\,,\qquad
    \Pi_X(u |_{z_-\, v_1 + Y}) =: \alpha_{-} V_1 + \beta_{-} V_2
  \end{align}
  satisfy the following approximate Lipschitz property:
  \begin{equation}
    \label{eq:ab-Lipschitz}
    \left| \zvec{\alpha_{+}}{\beta_{+}} - \zvec{\alpha_{-}}{\beta_{-}}  \right|
    \le \eta + C_0\,\eps\, | z_+ - z_-|  \,.
  \end{equation}
\end{lemma}

\begin{proof}
  (1) We argue by contradiction and assume that, for fixed $\eta$,
  there exist $R_j \to \infty$, $\lambda_j \to \lambda_0$,
  $\tau_j\to 0$, $\eps_j\to 0$, $f_j$ with $\| f_j \|_F \to 0$ and
  solutions $u_j$ with $\| u_j \|_{sL} = 1$ on the domains
  $\Omega_j = (0,R_j)\, v_1 \oplus \Sigma$ such that, for positions
  $r = r_j$ (with $r_j\to \infty$ and $R_j - r_j\to \infty$):
  \begin{equation}
    \label{eq:u-r-X-H1-not}
    \left\| u_j|_{r_j\, v_1 + Y} - \Pi_X( u_j |_{r_j\, v_1 + Y})
    \right\|_{H^1(r_j\, v_1 + Y)} > \eta\,.
  \end{equation}
  In the following, we work with this sequence and our aim is to
  derive a contradiction.

  The principle sketched in \eqref {eq:shifted-u} allows to shift the
  solutions by $r_j$. From now on, we consider these shifted solutions
  $\tilde u_j$.  The boundedness of $u_j$ allows us to select a
  subsequence and to find a limit function $\tilde u$ such that
  $\tilde u_j \to \tilde u$ converges weakly in $H^1(K)$ for every
  bounded subset of the form
  $K = (-l_0,l_0)\, v_1 \oplus \Sigma \subset \Omega$ for
  $l_0>0$. From now on, we work with this subsequence. As a limit
  function, $\tilde u$ also satisfies $\| \tilde u \|_{sL} \le 1$ and
  $\tilde\phi(x) = \tilde u(x) e^{i\xi\cdot x}$ has the solution
  property $\mP_0 \tilde\phi = \lambda_0 \tilde\phi$. Caccioppoli type
  estimates show that the sequence $\tilde u_j$ converges even
  strongly in $H^1(K)$.  The strong convergence
  $\tilde u_j \to \tilde u$ in $H^1(Y)$ implies that the limit
  $\tilde u$ satisfies on $Y$ inequality \eqref {eq:u-r-X-H1-not},
  \begin{equation}
    \label{eq:u-r-cons-24}
    \left\| \tilde u|_{Y} - \Pi_X( \tilde u |_{Y}) \right\|_{H^1(Y)}
    \ge \eta\,.
  \end{equation}

  We can now use the result $Y_\mP = B_\mP$ that was recalled before.
  The function $\tilde\phi$ is a bounded solution (bounded in the
  $sL$-norm) of $\mP_0 \tilde\phi = \lambda_0 \tilde\phi$, it is
  therefore an element of the space $B_\mP$.  Because of
  $Y_\mP = B_\mP$, it is also an element of $Y_\mP$. This means that
  it is a linear combination of the quasiperiodic solutions $\Phi_1$
  and $\Phi_2$ and, hence, the left-hand side of \eqref
  {eq:u-r-cons-24} vanishes. We found the desired contradiction.

  \medskip (2) We are given $\eta>0$. For a constant $C>0$ that is
  specified below, we choose the parameters
  $R_0, \mu_0, t_0, \eps_0, f_0 > 0$ according to (1) and $\eta/C$. By
  choosing $\eps_0$ sufficiently small, we can guarantee
  $\mu_1 \eps < \mu_0$ and $t_1 \eps < t_0$. Additionally, we demand
  $f_0 < \eta/C$.

  We use the piecewise affine cut-off function
  $\vth :\R v_1\oplus \Sigma\to [0,1]$ with $\vth\equiv 1$ in
  $[z_- + 1, z_+]\, v_1\oplus \Sigma$ and $\vth\equiv 0$ in
  $((-\infty,z_-] \cup [z_++1,\infty))\, v_1 \oplus \Sigma$.  The
  equation $\mP_{\eps}^+ \phi = \lambda \phi + f$ is tested with the
  test-function $\vth \Phi_\ell$ and the equation
  $\mP_0 \Phi_\ell = \lambda_0 \Phi_\ell$ is tested with the
  test-function $\vth \phi$.  Taking the difference of the results,
  all term cancel except for those that are generated by $f$, by the
  difference $\lambda - \lambda_0$, or by derivatives of the cut-off
  function. The gradient of the cut-off function is orthogonal to
  $v_2$ and hence parallel to $\kappa_1$; accordingly, the latter
  terms produce entries as in $F_{\ell,j}$, compare \eqref
  {eq:matrices-eff}. We find, using from (1) that the maximal
  deviation between $\phi$ and its projection is $\eta/C$,
  \begin{align*}
    &\left|\, \left[ \alpha_{+} F_{1,\ell}   + \beta_{+} F_{2,\ell} \right]
      - \left[ \alpha_{-} F_{1,\ell}   + \beta_{-} F_{2,\ell} \right]\, \right|
      \le  2\eta/C
      + \int_{(z_-, z_+)\, v_1 \oplus \Sigma} |(\lambda - \lambda_0) \phi + f|\\
    &\qquad \le  2\eta/C
      + \mu_1 \eps\, | z_+ - z_-|  + \|f\|_{F}\,.
  \end{align*}
  The flux-matrix $F\in \C^{2\times 2}$ is invertible, we therefore
  obtain for appropriately chosen $C$ (depending only on $F$) the
  estimate \eqref {eq:ab-Lipschitz}.

  The difference between $\mP_\eps^+$ and $\mP_0^+$ in the two weak
  formulations contributes a further term bounded by
  $C\eps\, |z_+ - z_-|$ (we use $\|u\|_{sL} \le 1$, a local
  $H^1$-bound from Caccioppoli's inequality and $\mA\in L^\infty$);
  this term has to be added on the right-hand side of the last
  estimate.  When a parameter $\tau$ is involved, the above proof
  remains valid; another error of order $\eps$ must be included on the
  right-hand side in the calculation.
\end{proof}

The next lemma quantifies the following expectation: An eigenfunction
of the problem for positive $\eps$ (with eigenvalue in the spectral
gap) decays so slowly that it is away from zero in a region of
diameter $1/\eps$.

\begin{lemma}[Comparison of norms]
  \label {lem:norm-comp}
  We study domains $\Omega = (0,R)\, v_1 \oplus \Sigma$ and the
  elliptic operators $\mP_{\eps}$ depending on $\eps > 0$,
  $\lambda\in \R$ with $\lambda - \lambda_0 = O(\eps)$, and
  $\tau \perp v_1$.  We consider functions $u\in H^1_\#(\Omega)$ such
  that $\phi(x) = u(x) e^{i(\xi + \eps\tau)\cdot x}$ satisfies
   \begin{equation}
    \label{eq:u-r-ass-2}
    \mP_{\eps} \phi - \lambda \phi = f \text { on } \Omega
  \end{equation}
  with a right-hand side that satisfies
  $\| f \|_F \le c_0 \| \phi \|_{sL}$ for sufficiently small $c_0$.
  Here, the natural Neumann boundary conditions on $\Sigma$ and
  $R v_1 \oplus \Sigma$ are included. Then, there exist constants
  $C_1, R_0, L_0, \eps_0 > 0$ such that, for $\eps\in (0,\eps_0)$ and
  $R \ge R_0$ with $\eps R \ge L_0$ holds:
  \begin{equation}
    \label{eq:comparison-norms}
    \| u \|^2_{sL} \le C_1\, \eps\, \| u \|^2_{L^2(\Omega)}\,.
  \end{equation}
\end{lemma}

\begin{proof}
  We argue by contradiction. Assuming that no constant $C_1$ as in
  \eqref {eq:comparison-norms} exists, we find a sequence $u_j$ of
  solutions to $\eps_j>0$ on domains
  $\Omega_j= (0,R_j)\, v_1 \oplus \Sigma$ with the properties
  $\eps_j\to 0$, $f_j\to 0$ and $R_j \to \infty$, with the
  normalization $\| u_j \|^2_{sL} = 1$ and the property
  $\eps_j\, \| u_j \|^2_{L^2(\Omega_j)} \to 0$. We derive a
  contradiction by distinguishing two cases.

  \smallskip Case (a). There exists a lower bound $\delta>0$, a
  subsequence $j\to\infty$ and a sequence of positions
  $z_j\in [0,R_j]\cap\Z$ with $z_j \to\infty$ and $R_j - z_j\to\infty$
  such that
  \begin{equation*}
    \| u_j |_{z_j v_1 + Y} \|_{L^2(z_j v_1 + Y)} \ge \delta\,.
  \end{equation*}
  In this case, we can use (2) of Lemma \ref
  {lem:properties-appr-efcts} (for a new and sufficiently small
  $\eta>0$, depending on $\delta$) and the approximate Lipschitz
  property \eqref {eq:ab-Lipschitz}, which holds for all sufficiently
  large $j$. We conclude that $u_j$ has an $L^2$-norm larger that
  $\delta/2$ on all cells that are of order $1/\eps_j$ away from $z_j$
  (in one direction).  This provides a contradiction to
  $\eps_j\, \| u_j \|^2_{L^2(\Omega_j)} \to 0$. Case (a) cannot occur.
  
  \smallskip Case (b). It remains to study the opposite case, which
  means: For every $\delta>0$, there is no subsequence $j\to\infty$
  with positions $z_j$ as in (a). This means that, for every
  $\delta>0$, there is $j_0, z_0\in \N$ with
  \begin{equation*}
    \forall j\ge j_0, z_0\le z \le R_j- z_0:\quad
    \| u_j |_{z v_1 + Y} \|_{L^2(z v_1 + Y)} < \delta\,.
  \end{equation*}
  We study the local limit function $u$ with $u_j\to u$ in $L^2$ on
  every bounded subset of $\Omega$. Without loss of generality, we
  assume that $u$ is non-vanishing on $(0,z_0) v_1\oplus \Sigma$ (we
  exploit the normalization of $u_j$ and note that the same argument
  works on the right boundary). The limit function $u$ is a solution
  to the limit problem. Furthermore, $u$ is decaying in
  $v_1$-direction in the sense that
  \begin{equation}
    \label{eq:decaying-solution}
    \forall \delta > 0\ \exists z_0\in \N\ \forall z \ge z_0:\quad
    \| u |_{z v_1 + Y} \|_{L^2(z v_1 + Y)} < \delta\,.
  \end{equation}
  Then $\phi = u e^{i\xi\cdot x}$ is a solution and quasiperiodic in
  $v_2$-direction, non-vanishing, decaying in $v_1$-direction by
  \eqref {eq:decaying-solution}.

  We claim that this solution $\phi$ provides a contradiction. In a
  first step, we extend $\phi$ in a quasiperiodic fashion in direction
  $v_2$ to all of $\{x\in \R^2 | \kappa_1\cdot x > 0\}$. We then
  reflect evenly across the axis $\R v_2$, the result is a solution
  $\tilde\phi$ to $\mP_0 \tilde\phi = \lambda_0 \tilde\phi$ on
  $\R^2$. The function $\tilde\phi$ satisfies a quasiperiodicity in
  $v_2$ and decays in direction $\kappa_1$. We can therefore consider
  $\tilde\phi$ as a decaying solution of a Helmholtz equation on a
  strip (extended along $\kappa_1$) with quasiperiodicity condition.
  Since, in the unperturbed periodic medium, all bounded solutions are
  quasiperiodic solutions, $Y_\mP = B_\mP$, such a solution cannot
  exist. We found a contradiction and have thus shown \eqref
  {eq:comparison-norms}.
\end{proof}

\subsubsection* {Strong two-scale convergence of eigenfunctions}

\begin{proposition}[Local strong two-scale convergence of
  eigenfunctions]
  \label{prop:compactness-twoscale} We consider the general setting of
  Theorem \ref {thm:main}.  Let $(u_j)_j$ be a sequence of approximate
  eigenfunctions in $\Omega_j$ for $\eps = \eps_j \to 0$ and
  $\Omega_j= (0,R_j)\, v_1 \oplus \Sigma$ with $R_j\to \infty$,
  $\eps_j R_j \ge L$ for a fixed $L \ge L_0$ ($L_0$ from Lemma \ref
  {lem:norm-comp}). We assume that every function $u_j$ is locally of
  class $H^1$, that it is normalized by
  $\| u_j \|^2_{L^2(\Omega_j)} = 1/\eps_j$ and that it satisfies
  $\mP_{\eps_j}(u_j) = \lambda_{\eps_j} u_j$ on $\Omega_j$, which
  includes the natural Neumann conditions on $\Sigma$ and
  $R_j\, v_1 \oplus\Sigma$.  We suppress the dependence on the
  parameter $\tau$.

  Then, the rescaled functions $u^\eps : \Omega_\eps\to \C$,
  $u^\eps(x) := u_j(x/\eps_j)$ on
  $\Omega_\eps = (0,L)\oplus \eps \Sigma$ are, along a subsequence,
  locally strongly two-scale convergent. More precisely: There exists
  a subsequence and a weak two-scale limit on thin domains $u_0$ of
  the sequence $u^\eps$; along this subsequence and with the limit
  function $u_0$, there holds
  \begin{equation}
    \frac1{\eps^{d-1}} \| u^\eps - u_0(\kappa_1 \cdot,\cdot/\eps) \|^2_{L^2(\Omega_\eps)}
    \to 0\,.
    \label{eq:str-2-scale}
  \end{equation}
\end{proposition}

\begin{proof}
  The bound $\eps^{-(d-1)} \| u^\eps \|^2_{L^2(\Omega_\eps)} \le 1$
  implies the existence of the weak two-scale limit on thin domains
  $u_0\in L^2(I\times Y, \C)$ in the sense of \eqref {eq:two-scale}
  with $I = (0,L)$.  As in the proof of Item 1. of Theorem \ref
  {thm:hom}, we obtain that, for two functions
  $\alpha, \beta \in L^2(I, \C)$, the weak two-scale limit has the
  form
  \begin{equation}
    \label{eq:u0-a-b-rep}
    u_0(r, y) = \alpha(r) V_1(y) + \beta(r) V_2(y)
    \quad \text{ for a.e. } r\in I\,,\ y\in Y\,.
  \end{equation}
  We have to show \eqref {eq:str-2-scale}.  For sufficiently large
  $j$, the normalization $\| u_j \|^2_{L^2(\Omega_+)} = 1/\eps_j$
  implies that the norms $\| u_j \|_{sL}$ are bounded by Lemma \ref
  {lem:norm-comp}.

  We define a new function $w_j :\Omega_+ \to \C$ as the cell-wise
  projection of $u_j$: Using the projection onto the Dirac point
  kernel $X = \C V_1 \oplus \C V_2$ we set, for every $z\in \Z$ with
  $z\, v_1 + Y \subset \Omega_+$,
  \begin{equation}
    \label{eq:wj}
    w_j|_{z\, v_1 + Y} := \Pi_X(u_j|_{z\, v_1 + Y})\,,\quad
    w_j(z\, v_1 + y) = \alpha_j(z) V_1(y) + \beta_j(z) V_2(y)\,.
  \end{equation}
  For the subsequent calculation, we extend $\alpha_j$ and $\beta_j$
  to constant functions on every interval $[z,z+1)$.

  \smallskip The sequence $w^\eps(x) := w_j(x/\eps_j)$ satisfies the
  same bounds as $u^\eps$. It converges weakly in two scales,
  $w^\eps\twoscaleto w$, and the limit is
  $w(r,y) = \tilde\alpha(r) V_1(y) + \tilde\beta(r) V_2(y)$. The
  coefficient functions $\tilde\alpha$ and $\tilde\beta$ are the
  limits of $\alpha^\eps(r) := \alpha_j(r/\eps_j)$ and
  $\beta^\eps(r) := \beta_j(r/\eps_j)$. There holds the strong
  $L^2(I,\C)$-convergence $\alpha^\eps\to \tilde\alpha$ and
  $\beta^\eps\to \tilde\beta$ by an Arzela-Ascoli argument since
  $\alpha^\eps$ and $\beta^\eps$ satisfy uniform Lipschitz-type bounds
  by Item (2) of Lemma \ref {lem:properties-appr-efcts}.  As a
  consequence, the weak two-scale convergence $w^\eps\twoscaleto w$ is
  actually a strong two-scale convergence on the domain
  $\Omega_\eps = (0,L)\oplus \eps \Sigma$.

  \smallskip The difference $u^\eps - w^\eps$ is small by \eqref
  {eq:u-r-X-H1} in Item (1) of Lemma \ref
  {lem:properties-appr-efcts}. As this difference is small, we obtain
  $\tilde\alpha = \alpha$, $\tilde\beta = \beta$, and the strong
  two-scale convergence of $u^\eps$ as claimed in \eqref
  {eq:str-2-scale}.
\end{proof}

\paragraph{Acknowledgements:} This contribution benefited from helpful
comments by Patrick Friemel and Jakob Schütz on an earlier draft.

\printbibliography

\end{document}
